\documentclass[11pt]{article}
\usepackage[margin=1.0truein]{geometry}

\usepackage{setspace}   % line spacing
\usepackage{pdflscape}  % landscape pages
\usepackage{microtype}  % microtypography
\usepackage{xcolor}     % colors

\usepackage{amsmath,amssymb,amsthm} % AMS math
\usepackage{mathtools}              % amsmath extensions
\usepackage{mathrsfs}               % \mathscr
\usepackage{latexsym}               % extra symbols
\usepackage{bm}                     % bold math
\usepackage{wrapfig}                          % wrapped figures
\usepackage[subrefformat=parens]{subcaption} % subcaptions

\usepackage{array,booktabs,multirow,diagbox,threeparttable,siunitx,tabularx}
\newcolumntype{P}[1]{>{\centering\arraybackslash}p{#1}} % centered p-column
\newcolumntype{C}{>{\centering\arraybackslash}X}        % centered X-column
\usepackage{pbox} % paragraph box

\usepackage{algorithm}
\usepackage[noend]{algpseudocode}

\algnewcommand{\Break}{\textbf{break}}
\algnewcommand{\algorithmicgoto}{\textbf{go to} Line}
\algnewcommand{\Goto}[1]{\algorithmicgoto~\ref{#1}}
\algblockdefx{MRepeat}{EndRepeat}{\textbf{repeat}}{}
\algnotext{EndRepeat}

\usepackage[sort&compress,numbers,square]{natbib}
\usepackage{thmtools,thm-restate}

\usepackage{url}       % \url
\usepackage{multicol}  % multi-column text
\usepackage{wasysym}   % extra symbols
\usepackage{adjustbox} % box adjustment
\usepackage{xparse}    % command definitions
\usepackage{authblk}   % author blocks
\usepackage{xspace}    % smart spaces
\usepackage{enumitem}  % list customization

\usepackage{hyperref}
\usepackage{cleveref}

\expandafter\def\csname ver@etex.sty\endcsname{3000/12/31}

\usepackage{autonum} % number only referenced equations

\makeatletter
\autonum@generatePatchedReferenceCSL{Cref} % fix cleveref + autonum
\makeatother

\hypersetup{
  hypertexnames=false,
  colorlinks,
  linkcolor={green!35!black},
  citecolor={green!35!black},
  urlcolor={blue!50!black}
}
\declaretheoremstyle[
  shaded={bgcolor=gray!15},
]{thmsty}

\declaretheorem[
  name=Theorem,
  refname={Theorem,Theorems},
  style=thmsty,
]{theorem}

\declaretheorem[
  name=Proposition,
  refname={Proposition,Propositions},
  style=thmsty,
]{proposition}

\declaretheorem[
  name=Lemma,
  refname={Lemma,Lemmas},
  style=thmsty,
]{lemma}

\declaretheorem[
  name=Assumption,
  refname={Assumption,Assumptions},
  style=thmsty,
]{assumption}

\declaretheorem[
  name=Condition,
  refname={Condition,Conditions},
  style=thmsty,
]{condition}

\crefname{algorithm}{Algorithm}{Algorithms}
\crefname{line}{Line}{Lines}
\makeatletter
\AddToHook{env/algorithmic/begin}{\def\@currentcounter{ALG@line}}
\makeatother
\crefalias{ALG@line}{line}
\crefname{section}{Section}{Sections}
\crefname{appendix}{Appendix}{Appendices}
\crefname{table}{Table}{Tables}
\crefname{figure}{Figure}{Figures}

\crefname{equation}{}{}
\Crefname{equation}{Eq.}{Eqs.}

\setlist[itemize]{
  topsep=0.1\baselineskip,
  itemsep=0\baselineskip,
  leftmargin=1.5em,
}

\setlist[enumerate]{
  font=\upshape,
  label=(\alph*),
  ref=(\alph*),
  topsep=0.1\baselineskip,
  itemsep=0\baselineskip,
  leftmargin=2em,
}

\newlist{enuminasm}{enumerate}{1}
\setlist[enuminasm]{
  font=\upshape,
  label=(\alph*),
  ref=\theassumption(\alph*),
  topsep=0.4\baselineskip,
  itemsep=0\baselineskip,
  leftmargin=2em,
}
\crefalias{enuminasmi}{assumption}

\newlist{enuminthm}{enumerate}{1}
\setlist[enuminthm]{
  font=\upshape,
  label=(\alph*),
  ref=\thetheorem(\alph*),
  topsep=0.4\baselineskip,
  itemsep=0\baselineskip,
  leftmargin=2em,
}
\crefalias{enuminthmi}{theorem}

\newlist{enuminlem}{enumerate}{1}
\setlist[enuminlem]{
  font=\upshape,
  label=(\alph*),
  ref=\thelemma(\alph*),
  topsep=0.4\baselineskip,
  itemsep=0\baselineskip,
  leftmargin=2em,
}
\crefalias{enuminlemi}{lemma}

\newlist{enuminprop}{enumerate}{1}
\setlist[enuminprop]{
  font=\upshape,
  label=(\alph*),
  ref=\theproposition(\alph*),
  topsep=0.4\baselineskip,
  itemsep=0\baselineskip,
  leftmargin=2em,
}
\crefalias{enuminpropi}{proposition}

\newlist{enumincond}{enumerate}{1}
\setlist[enumincond]{
  font=\upshape,
  label=(\alph*),
  ref=\thecondition(\alph*),
  topsep=0.4\baselineskip,
  itemsep=0\baselineskip,
  leftmargin=2em,
}
\crefalias{enumincondi}{condition}
\DeclareMathOperator{\diag}{diag}

\DeclareMathOperator{\tr}{tr}
\DeclareMathOperator{\Span}{span}

\DeclareMathOperator*{\argmax}{argmax}
\DeclareMathOperator*{\argmin}{argmin}

\DeclareMathOperator{\PP}{\mathbb{P}}
\DeclareMathOperator{\EE}{\mathbb{E}}

\DeclarePairedDelimiter\ceil{\lceil}{\rceil}

\DeclarePairedDelimiterX\inner[2]{\langle}{\rangle}{{#1},{#2}}
\DeclarePairedDelimiter\abs{\lvert}{\rvert}
\DeclarePairedDelimiter\norm{\lVert}{\rVert}

\providecommand\given{}
\newcommand\SetSymbol[1][]{%
  \nonscript\:#1\vert
  \allowbreak
  \nonscript\:
  \mathopen{}%
}

\DeclarePairedDelimiter\prn{(}{)}
\DeclarePairedDelimiter\brk{[}{]}
\DeclarePairedDelimiter\set{\lbrace}{\rbrace}

\DeclarePairedDelimiterX\Prn[2]{(}{)}{%
  \renewcommand\given{\SetSymbol[\delimsize]}%
  #1\given#2%
}

\DeclarePairedDelimiterX\Brk[2]{[}{]}{%
  \renewcommand\given{\SetSymbol[\delimsize]}%
  #1\given#2%
}

\DeclarePairedDelimiterX\Set[2]{\lbrace}{\rbrace}{%
  \renewcommand\given{\SetSymbol[\delimsize]}%
  #1\given#2%
}

\newcommand{\N}{\mathbb N}

\newcommand{\R}{\mathbb R}

\newcommand{\0}{\mathbf 0}
\newcommand{\pd}{\mathbb S_{++}}

\newcommand{\e}{\mathrm{e}}
\newcommand{\dd}{\mathrm{d}}
\renewcommand{\O}{\mathrm{O}}

\renewcommand{\epsilon}{\varepsilon}
\newcommand{\pr}[2][]{\PP\nolimits\prn[#1]{#2}}

\NewDocumentCommand{\ex}{s o d<> m}{%
  \IfBooleanTF{#1}{%
    \IfValueTF{#3}{\EE_{#3}\brk*{#4}}{\EE\brk*{#4}}%
  }{%
    \IfValueTF{#3}{%
      \IfNoValueTF{#2}{\EE_{#3}\brk{#4}}{\EE_{#3}\brk[#2]{#4}}%
    }{%
      \IfNoValueTF{#2}{\EE\brk{#4}}{\EE\brk[#2]{#4}}%
    }%
  }%
}

\NewDocumentCommand{\cex}{s o d<> m m}{%
  \IfBooleanTF{#1}{%
    \IfValueTF{#3}{\EE_{#3}\Brk*{#4}{#5}}{\EE\Brk*{#4}{#5}}%
  }{%
    \IfValueTF{#3}{%
      \IfNoValueTF{#2}{\EE_{#3}\Brk{#4}{#5}}{\EE_{#3}\Brk[#2]{#4}{#5}}%
    }{%
      \IfNoValueTF{#2}{\EE\Brk{#4}{#5}}{\EE\Brk[#2]{#4}{#5}}%
    }%
  }%
}

\usepackage{CJKutf8}

\newcommand{\mathInd}{\hphantom{{}={}}}

\newcommand{\email}[1]{\href{mailto:#1}{\nolinkurl{#1}}}
\usepackage[normalem]{ulem}
\makeatletter
\newcommand{\markcolor}[1]{\color{#1}\hypersetup{linkcolor=#1, citecolor=#1}}
\DeclareRobustCommand{\revised}[1]{\ifmmode\begingroup\markcolor{blue}#1\endgroup\else{\markcolor{blue}#1}\fi}

\DeclareRobustCommand{\deleted}[1]{\ifmmode\deleted@math{#1}\else{\markcolor{red}\deleted@boxrefs\deleted@text{#1}}\fi}

\newcommand{\deleted@math}[1]{%
  \deleted@nobreak
  \begingroup\markcolor{red}%
  \deleted@lines{#1}{\deleted@rule\kern-\wd\z@}#1\deleted@lines{#1}{\kern-\wd\z@\deleted@rule}%
  \endgroup}
\newcommand{\deleted@lines}[2]{\mathchoice
  {\deleted@line\displaystyle{.83ex}{#1}{#2}}{\deleted@line\textstyle{.83ex}{#1}{#2}}%
  {\deleted@line\scriptstyle{.57ex}{#1}{#2}}{\deleted@line\scriptscriptstyle{.45ex}{#1}{#2}}}
\newcommand{\deleted@line}[4]{\setbox\z@\hbox{$\m@th#1#3$}\dimen@=#2\relax#4}
\newcommand{\deleted@rule}{%
  \vrule height \dimexpr\dimen@+.25pt\relax depth \dimexpr.25pt-\dimen@\relax width \wd\z@}
\newcommand{\deleted@nobreak}{%
  \binoppenalty\@M \relpenalty\@M \medmuskip=1\medmuskip \thickmuskip=1\thickmuskip
  \ifnum\currentgrouptype=14 \aftergroup\deleted@nobreak\fi}
\ExplSyntaxOn
\seq_new:N \l__deleted_pars_seq
\tl_new:N \l__deleted_first_tl
\cs_new_protected:Npn \deleted@text #1
  {
    \tl_if_in:nnTF {#1} { \par }
      {
        \seq_set_split:Nnn \l__deleted_pars_seq { \par } {#1}
        \seq_pop_left:NN \l__deleted_pars_seq \l__deleted_first_tl
        \tl_if_head_is_space:nT {#1} { \c_space_tl }
        \exp_args:NV \__deleted_sout:n \l__deleted_first_tl
        \seq_map_inline:Nn \l__deleted_pars_seq { \par \__deleted_sout:n {##1} }
      }
      { \sout {#1} }
  }
\cs_new_protected:Npn \__deleted_sout:n #1 { \tl_if_blank:nF {#1} { \sout {#1} } }
\ExplSyntaxOff
\AddToHook{begindocument/end}{%
  \let\deleted@cref\cref \let\deleted@Cref\Cref
  \let\deleted@citep\citep \let\deleted@citet\citet}
\NewDocumentCommand{\deleted@boxref}{m s m}{\mbox{\IfBooleanTF{#2}{#1*}{#1}{#3}}}
\NewDocumentCommand{\deleted@boxcite}{m s o o m}{\mbox{\IfBooleanTF{#2}{\deleted@cite{#1*}}{\deleted@cite{#1}}{#3}{#4}{#5}}}
\newcommand{\deleted@cite}[4]{\IfNoValueTF{#2}{#1{#4}}{\IfNoValueTF{#3}{#1[#2]{#4}}{#1[#2][#3]{#4}}}}
\newcommand{\deleted@boxrefs}{%
  \def\cref{\deleted@boxref\deleted@cref}\def\Cref{\deleted@boxref\deleted@Cref}%
  \def\citep{\deleted@boxcite\deleted@citep}\def\citet{\deleted@boxcite\deleted@citet}}
\makeatother

\DeclareMathOperator{\BFGS}{BFGS}
\newcommand{\Proposed}{\textsf{Proposed}\xspace}
\newcommand{\AlgBFGS}{\textsf{BFGS}\xspace}
\newcommand{\AlgRN}{\textsf{RN}\xspace}
\newcommand{\AlgJKRM}{\textsf{JKRM}\xspace}
\newcommand{\AlgLYZ}{\textsf{LYZ}\xspace}
\newcommand{\AlgGD}{\textsf{GD}\xspace}
\newcommand{\DataVowel}{\texttt{vowel}\xspace}
\newcommand{\DataCovtype}{\texttt{covtype}\xspace}

\title{Optimal Curvature Pairs for BFGS: Global Superlinear and Doubly Exponential Convergence}
\author[1]{Junichi Kumada}
\author[1]{Naoki Marumo\thanks{Corresponding author. E-mail: \email{marumo.naoki@gmail.com}}}
\author[1,2]{Akiko Takeda}

\affil[1]{\normalsize Graduate School of Information Science and Technology, University of Tokyo, Tokyo, Japan}
\affil[2]{\normalsize RIKEN Center for Advanced Intelligence Project, Tokyo, Japan}

\date{}

\begin{document}
\maketitle

\begin{abstract}
  We identify the curvature pair that improves the Hessian approximation the most in a single BFGS update, as measured by the log-determinant divergence.
  This optimal pair is given in closed form by the extreme generalized eigenpairs of the target Hessian and its current approximation.
  Based on this pair, we propose a BFGS method for minimizing strongly convex functions with Lipschitz continuous gradients and Hessians.
  The method is parameter-free in that it requires no prior knowledge of problem-dependent constants.
  With eigenpairs approximated to a fixed relative accuracy, it converges globally at the superlinear rate $\exp(-\Omega(k^2))$ once the iteration count $k$ exceeds $\tilde \O(n + \kappa)$, where $n$ is the dimension and $\kappa$ is the condition number.
  With exact eigenpairs, it attains the doubly exponential rate $\exp(-\e^{\Omega(k)})$, which is faster than the non-asymptotic rates of existing BFGS-type methods.
  Numerical experiments show that the proposed method requires fewer iterations than these methods.
\end{abstract}

\smallskip
\begin{description}[leftmargin=!,labelwidth=\widthof{\bfseries Keywords:}]
  \item[Keywords:]
  Quasi-Newton method,
  BFGS update,
  parameter-free algorithm,
  superlinear convergence,
  non-asymptotic convergence rate,
  log-determinant divergence
  \item[MSC2020:]
  90C53, 90C30, 90C25, 65K05
\end{description}
\smallskip

\section{Introduction}
\label{sec:introduction}
We consider the unconstrained optimization problem
\begin{align}
  \min_{x \in \R^n} \ f(x),
\end{align}
where $n \geq 2$ and $f \colon \R^n \to \R$ satisfies the following assumption.
\begin{assumption}
  \label{asm:function}
  Let $\mu, L, M > 0$ be constants.
  \begin{enuminasm}
    \item \label{asm:function-hessian-bounds}
    $\mu I \preceq \nabla^2 f(x) \preceq L I$ for all $x \in \R^n$.
    \item \label{asm:function-hessian-lipschitz}
    $\norm*{\nabla^2 f(x) - \nabla^2 f(y)} \leq M \norm{x - y}$ for all $x, y \in \R^n$.
  \end{enuminasm}
\end{assumption}
\Cref{asm:function-hessian-bounds} implies that $f$ has a unique minimizer $x^*$.
Let $f_* \coloneqq f(x^*)$ and $\kappa \coloneqq L / \mu \geq 1$.

The BFGS method~\citep{broyden1970convergence,fletcher1970approach,goldfarb1970family,shanno1970conditioning} is among the most successful algorithms for unconstrained optimization.
It maintains a positive definite approximation $B$ of the Hessian and updates it by
\begin{equation}
  B_+
  =
  \BFGS(B, s, y)
  \coloneqq
  B
  - \frac{B s s^\top B}{\inner*{s}{B s}}
  + \frac{y y^\top}{\inner*{y}{s}},
  \label{eq:bfgs-update}
\end{equation}
where $(s, y) \in \R^n \times \R^n$ is a \emph{curvature pair} satisfying $\inner{y}{s} > 0$.
The updated matrix $B_+$ satisfies the secant equation $B_+ s = y$; thus, the pair $(s, y)$ determines how $B$ is corrected.
In the classical method, the pair $(s, y)$ is chosen as $s = x_{k+1} - x_k$ and $y = \nabla f(x_{k+1}) - \nabla f(x_k)$, where $(x_k)_{k \in \N}$ is the iterate sequence.
This choice requires no extra computation, but $s$ is not selected with the aim of improving the Hessian approximation.

Several variants of the BFGS method~\citep{rodomanov2021greedy,lin2022explicit,jin2022sharpened} instead aim to improve the Hessian approximation through the choice of the curvature pair $(s, y)$.
With this choice, they achieve faster local superlinear convergence than classical BFGS: the non-asymptotic rate improves from $\exp(-\Omega(k \log k))$ \citep{rodomanov2022rates,rodomanov2021results} to $\exp(-\Omega(k^2))$ \citep{rodomanov2021greedy,lin2022explicit,jin2022sharpened}.
However, these methods do not choose the pair that improves the Hessian approximation the most.
This raises two questions:
\begin{enumerate}[label=Question~\arabic*., ref=Question~\arabic*, leftmargin=*]
  \item \label{q:optimal-pair}
  Which curvature pair improves the Hessian approximation the most in a single BFGS update?
  \item \label{q:rate}
  Can the BFGS method attain a non-asymptotic rate faster than $\exp(-\Omega(k^2))$ if it uses such a pair at every iteration, regardless of the cost of computing the pair?
\end{enumerate}

To formulate \ref{q:optimal-pair}, let $B \in \pd^n$ be the current Hessian approximation and $G \in \pd^n$ be a target for $B$, such as $\nabla^2 f(x_{k+1})$.
We consider the following two problems:
\begin{align}
  \min_{s, y \in \R^n}\;
  D \prn[\big]{\BFGS(B, s, y),\, G}
  \quad
  \text{subject to } \inner*{y}{s} > 0,
  \label{eq:intro-forward-problem}
  \\
  \min_{s, y \in \R^n}\;
  D \prn[\big]{G,\, \BFGS(B, s, y)}
  \quad
  \text{subject to } \inner*{y}{s} > 0,
  \label{eq:intro-reverse-problem}
\end{align}
where $D$ is the log-determinant divergence defined for $X, Y \in \pd^n$ by
\begin{align}
  D(X, Y) \coloneqq \tr(Y^{-1} X) - \log \det(Y^{-1} X) - n.
  \label{eq:intro-logdet-divergence}
\end{align}
This divergence is a standard measure in the variational theory of quasi-Newton updates \citep{fletcher1991variational}.
Since it is not symmetric, we consider both orders of its arguments.

\paragraph{Contributions.}
We answer both questions.
Our contributions are as follows.
\begin{itemize}
  \item
  \textbf{\Cref{sec:optimal-curvature-pair}.}
  We provide a closed-form solution that is optimal for both problems~\cref{eq:intro-forward-problem,eq:intro-reverse-problem}.
  This solution is determined by the extreme eigenpairs of $B^{-1} G$, namely those for its smallest and largest eigenvalues.
  This answers \ref{q:optimal-pair}.

  \item
  \textbf{\Cref{sec:algorithm}.}
  Based on this optimal curvature pair, we propose a BFGS method with a gradient-descent safeguard.
  The algorithm is parameter-free in that it does not require any prior knowledge of problem-dependent constants, such as $\mu$, $L$, and $M$.

  \item
  \textbf{\Cref{sec:global-superlinear-convergence}.}
  The method converges globally when the extreme eigenpairs are approximated to a fixed relative accuracy $\epsilon \in [0, \frac{1}{2})$ at every iteration.
  The convergence is linear at first and superlinear afterward.
  Specifically, there exists $K_1 = \tilde \O(n + \kappa)$ such that
  \begin{equation}
    \frac{f(x_k) - f_*}{f(x_{K_1}) - f_*}
    \leq
    \exp \prn*{- \frac{(1 - 2 \epsilon)^2 (k - K_1)^2}{6 n}}
    \leq
    \exp \prn*{- \Omega(k^2)}
    \quad \text{for all } k \geq K_1,
    \label{eq:intro-superlinear-rate}
  \end{equation}
  where $\tilde \O(\cdot)$ hides logarithmic factors in $\O(\cdot)$.

  \item
  \textbf{\Cref{sec:exact-doubly-exponential-convergence}.}
  If these eigenpairs are computed exactly at every iteration, the method converges globally at a doubly exponential rate.
  Specifically, there exists $K_2 = \tilde \O(n + \kappa)$ such that
  \begin{equation}
    \frac{f(x_k) - f_*}{f(x_{K_2}) - f_*}
    \leq
    \exp \prn*{2 - 2 \rho^{k - K_2}}
    \leq
    \exp \prn*{- \e^{\Omega(k)}}
    \quad \text{for all } k \geq K_2,
    \label{eq:intro-doubly-exponential-rate}
  \end{equation}
  where $\rho > 1$ is the positive root of $\rho^n = \rho^{n-1} + 1$.
  This answers \ref{q:rate} affirmatively.
\end{itemize}

Any eigensolver can be used to approximate the extreme eigenpairs.
For example, the Lanczos method attains the fixed relative accuracy with high probability, using $\O(\log n)$ Hessian-vector products (see \cref{prop:random-start-lanczos}).
In contrast, exact eigenpairs are generally much more expensive to compute, so the result of \cref{sec:exact-doubly-exponential-convergence} is mainly of theoretical interest.

\paragraph{Notation.}
Let $\N \coloneqq \set{0, 1, 2, \dots}$, and let $\pd^n$ denote the set of $n \times n$ symmetric positive definite matrices.
For vectors, $\inner*{u}{v} \coloneqq u^\top v$ and $\norm{\cdot}$ is the Euclidean norm; for matrices, $\norm{\cdot}$ is the operator norm.
For $A \in \pd^n$, let $\inner*{u}{v}_A \coloneqq \inner*{u}{A v}$ and $\norm{u}_A \coloneqq \sqrt{\inner*{u}{u}_A}$.
For a symmetric positive semidefinite matrix $A$, let $A^{1/2}$ denote its positive semidefinite square root.

For any matrix $A \in \R^{n \times n}$ with positive real eigenvalues, let $0 < \lambda_1(A) \leq \cdots \leq \lambda_n(A)$ denote the eigenvalues of $A$.
For $X, Y \in \pd^n$, the eigenvalues of $Y^{-1} X$ are real and positive since $Y^{-1} X$ is similar to $Y^{-1/2} X Y^{-1/2} \in \pd^n$.
With this notation, the log-determinant divergence $D$ defined in \cref{eq:intro-logdet-divergence} can be written as
\begin{align}
  D(X, Y)
  =
  \sum_{i=1}^n \phi \prn*{\lambda_i(Y^{-1} X)},
  \quad \text{where} \quad
  \phi(t) \coloneqq t - 1 - \log t.
  \label{eq:def-divergence}
\end{align}

\section{Related work}
\label{sec:related-work}
This section reviews previous studies from several perspectives and relates them to this work.

\paragraph{Optimality of quasi-Newton updates.}
Standard optimality results for quasi-Newton updates fix the curvature pair $(s, y)$ and optimize the update of a Hessian approximation $B$.
\citet{fletcher1991variational} showed that
\begin{align}
  \BFGS(B, s, y)
  =
  \argmin_{X \in \pd^n,\ X s = y}\;
  D(X, B),
\end{align}
where $D$ is the log-determinant divergence defined in \cref{eq:intro-logdet-divergence}.
In contrast, the Davidon--Fletcher--Powell (DFP) update minimizes $D(B, X)$ over the same set \citep{fletcher1991variational}.
Further variational characterizations of the BFGS and DFP updates are given in \citep{goldfarb1970family,guler2009duality,kanamori2013bregmanI}.
Another line of work also fixes the curvature pair $(s, y)$ and selects an update from a parametric family by minimizing a condition number or a related measure \citep{davidon1975optimally,oren1976optimal,dennis1993sizing}.
Problems~\cref{eq:intro-forward-problem,eq:intro-reverse-problem} reverse the roles: they fix the update formula and optimize the curvature pair.
Moreover, a single curvature pair solves both problems, even though the two orders of $D$ yield different updates, namely BFGS and DFP, when a pair is fixed.

\paragraph{Asymptotic convergence theory.}
Classical results show that BFGS converges locally and superlinearly \citep{broyden1973local,dennis1974characterization}: if the initial point and the initial matrix are sufficiently close to $x^*$ and $\nabla^2 f(x^*)$, respectively, then $\norm{x_{k+1} - x^*} / \norm{x_k - x^*} \to 0$ as $k \to \infty$.
With exact line searches, BFGS converges $n$-step quadratically, that is, $\norm{x_{k+n} - x^*} = \O(\norm{x_k - x^*}^2)$ \citep{burmeister1973konvergenzordnung,schuller1974konvergenzordnung}, which implies doubly exponential convergence.
\citet{ritter1980rate} proved the sharper bound $\norm{x_{k+1} - x^*} = \O(\norm{x_k - x^*} \norm{x_{k-n+1} - x^*})$ under an assumption on the iterates, without which this bound can fail even for a function satisfying \cref{asm:function} \citep{xu2026counterexample}.
All the guarantees above are only asymptotic: they do not indicate when the fast convergence begins.
In contrast, \cref{sec:exact-doubly-exponential-convergence} establishes the following analogue of the bound in \citep{ritter1980rate} under \cref{asm:function} alone:
\begin{align}
  f(x_{k+1}) - f_*
  \leq
  C
  \prn[\big]{f(x_k) - f_*}
  \prn[\big]{f(x_{k-n+1}) - f_*}
  \quad \text{for all } k \geq K_2,
  \label{eq:related-exact-recurrence}
\end{align}
where $C$ and $K_2$ are explicit constants.

\begin{table}[t]
  \caption{Non-asymptotic superlinear convergence guarantees for BFGS-type methods under \cref{asm:function}.
    ``Rate'' is the leading term in $k$ of an upper bound on $\log(f(x_k) - f_*)$.
    Here, $\rho > 1$ is the positive root of $\rho^n = \rho^{n-1} + 1$.}
  \label{tab:method-strengths}
  \centering
  \begingroup
  \setlength{\tabcolsep}{5pt}
  \renewcommand{\arraystretch}{1.35}
  \begin{threeparttable}
    \begin{tabular}{@{}lllllc@{}}
      \toprule
      &
      Reference
        & Choice of $s$
        & Rate
        & Starting moment\tnote{a}
        & Parameter-free \\
      \midrule
      Local
        & \citep{rodomanov2022rates,rodomanov2021results}
        & $x_{k+1} - x_k$
        & $-k\log k$
        &
        & \\

        & \citep{jin2023nonasymptotic}
        & $x_{k+1} - x_k$
        & $-k\log k$
        &
        & $\checkmark$ \\

        & \citep{rodomanov2021greedy}
        & \cref{eq:rw-coordinate-s}
        & $-\frac{k^2}{n\kappa}$
        &
        & \\

        & \citep{jin2022sharpened}
        & $x_{k+1} - x_k$ and \cref{eq:rw-coordinate-s}
        & $-\frac{k^2}{n\kappa}$
        &
        & \\

        & \citep{lin2022explicit}
        & \cref{eq:rw-scaled-s}
        & $-\frac{k^2}{n}$
        &
        & \\
      \midrule
      Global
        & \citep{jin2025nonasymptotic,jin2024nonasymptotic}
        & $x_{k+1} - x_k$
        & $-k\log k$
        & $\O(n\kappa) + \cdots$
        & $\checkmark$ \\

        & \citep{rodomanov2024global}
        & $x_{k+1} - x_k$
        & $-k\log k$
        & $\tilde{\O}(n\kappa+\kappa^2)$
        & $\checkmark$ \\

        & \citep{rodomanov2024global}
        & $x_{k+1} - x_k$
        & $-k\log k$
        & $\tilde{\O}(n+\kappa^2)$
        & \\

        & \citep{du2024distributed}
        & \cref{eq:rw-coordinate-s}
        & $-\frac{k^2}{n\kappa}$
        & $\tilde{\O}\prn[\big]{\frac{n^2\kappa^2 M}{\mu^2} \norm{\nabla f(x_0)}}$
        & \\

        & \textbf{\Cref{sec:global-superlinear-convergence}}
        & Inexact extreme eigenpairs
        & $-\frac{k^2}{n}$
        & $\tilde{\O}(n+\kappa)$
        & $\checkmark$ \\

        & \textbf{\Cref{sec:exact-doubly-exponential-convergence}}
        & Exact extreme eigenpairs
        & $-\rho^k$
        & $\tilde{\O}(n+\kappa)$
        & $\checkmark$ \\
      \bottomrule
    \end{tabular}
    \begin{tablenotes}
      \footnotesize
      \item[a] Left blank for the local guarantees: their starting moments cannot be fairly compared with one another, since their assumptions on the initial point and the initial matrix differ.
      Nor can they be compared with the global ones.
    \end{tablenotes}
  \end{threeparttable}
  \endgroup
\end{table}

\paragraph{Non-asymptotic convergence rates.}
More recent results establish non-asymptotic rates of local and global superlinear convergence, as summarized in \cref{tab:method-strengths}.
For classical BFGS, the local rate $\exp(-\Omega(k \log k))$ has been established \citep{rodomanov2022rates,rodomanov2021results,jin2023nonasymptotic}, and global rates of the same form have since been obtained with line searches \citep{jin2025nonasymptotic,rodomanov2024global,jin2024nonasymptotic}.
These global rates hold after an explicit number of iterations from an arbitrary initial point; this number is often referred to as the starting moment~\citep{lin2022explicit,rodomanov2024global}.

Faster local rates were obtained by setting $y = \nabla^2 f(x_{k+1}) s$ with $s$ chosen independently of the step $x_{k+1} - x_k$.
Two such choices of $s$ are
\begin{align}
  s
  &\in
  \argmax_{s' \in \set*{e_1, \dots, e_n}} \frac{\inner*{B_k s'}{s'}}{\inner*{\nabla^2 f(x_{k+1}) s'}{s'}},
  \label{eq:rw-coordinate-s}\\
  s
  &\in
  \argmax_{s' \in \set*{F_k^\top e_1, \dots, F_k^\top e_n}} \inner*{\nabla^2 f(x_{k+1})^{-1} B_k s'}{B_k s'},
  \label{eq:rw-scaled-s}
\end{align}
where $e_1, \dots, e_n$ are the standard basis vectors of $\R^n$ and $F_k \in \R^{n \times n}$ satisfies $F_k^\top F_k = B_k^{-1}$.
The choice~\cref{eq:rw-coordinate-s} yields the local rate $\exp(-\Omega(k^2 / (n \kappa)))$ \citep{rodomanov2021greedy}, and the choice~\cref{eq:rw-scaled-s} yields $\exp(-\Omega(k^2 / n))$ \citep{lin2022explicit}.
Updates using \cref{eq:rw-coordinate-s} were also combined with the classical update \citep{jin2022sharpened} and shown to attain a global rate \citep{du2024distributed}.
However, the choice~\cref{eq:rw-coordinate-s} requires the diagonal of the Hessian and is thus efficient only when $f$ has a special structure that makes this diagonal cheap.
Randomized variants~\citep{rodomanov2021greedy,lin2022explicit,jin2022sharpened} access the Hessian only through Hessian-vector products and attain the same local rates with high probability \citep{lin2022explicit,jin2022sharpened}.

Our method uses the extreme eigenpairs of $B_k^{-1} \nabla^2 f(x_{k+1})$ and attains the rate $\exp(-\Omega(k^2 / n))$ globally, whereas this rate is only local in \citep{lin2022explicit}.
Compared with the global result in \citep{du2024distributed}, our method attains a faster rate and a starting moment with a better dependence on $n$ and $\kappa$.
Unlike the methods using \cref{eq:rw-coordinate-s,eq:rw-scaled-s} and their randomized variants, our method is parameter-free.
Like these variants, it accesses the Hessian only through Hessian-vector products when it uses the Lanczos method.

\paragraph{Doubly exponential convergence for nonlinear equations.}
Doubly exponential convergence is also known for quasi-Newton methods for systems of $n$ nonlinear equations.
Broyden's method converges $2n$-step quadratically \citep{gay1979some}, and an adjoint Broyden method attains an R-order of at least the positive root of $t^{n+1} = t^n + 1$ \citep{griewank2008optimal}.
More recently, a variant of Anderson acceleration has been shown to satisfy $\norm*{x_{k+n+1} - x^*} = \O(\norm*{x_k - x^*}^2)$ with an explicit constant \citep{ye2024anderson}.
However, these results are local: the initial point must be close to a solution.
In \cref{sec:exact-doubly-exponential-convergence}, we establish doubly exponential convergence of a BFGS method from any initial point with explicit constants.

\section{Preliminaries}
\label{sec:preliminaries}

For $B \in \pd^n$ and $s, y \in \R^n$ with $\inner*{y}{s} > 0$, the matrix $B_+ \coloneqq \BFGS(B, s, y)$ satisfies the following standard identities (e.g., \citep[Eqs.~(6.17) and (6.45)]{nocedal2006numerical}):
\begin{align}
  B_+^{-1}
  &=
  \prn*{
    I - \frac{s y^\top}{\inner*{y}{s}}
  }
  B^{-1}
  \prn*{
    I - \frac{y s^\top}{\inner*{y}{s}}
  }
  + \frac{s s^\top}{\inner*{y}{s}},
  \label{eq:H-formula}\\
  \det B_+
  &=
  \frac{\inner*{y}{s}}{\norm{s}_B^2}
  \det B.
  \label{eq:bfgs-determinant-identity}
\end{align}
The following lemma, which will be used later, gives the change in the divergence $D$ after one BFGS update.

\begin{lemma}
  Let $B, G \in \pd^n$ and $s, y \in \R^n$ be such that $\inner*{y}{s} > 0$, and let $B_+ \coloneqq \BFGS(B, s, y)$.
  Then, the following holds:
  \begin{align}
    D(B_+, G)
    - D(B, G)
    &=
    - \frac{\norm{B s}_{G^{-1}}^2}{\norm{s}_B^2}
    + \frac{\norm{y}_{G^{-1}}^2}{\inner*{y}{s}}
    - \log \frac{\inner*{y}{s}}{\norm{s}_B^2},
    \label{eq:general-forward-logdet-difference}\\
    D(G, B_+)
    - D(G, B)
    &=
    - \frac{2 \inner*{G s}{y}_{B^{-1}}}{\inner*{y}{s}}
    + \frac{\norm{s}_G^2 \norm{y}_{B^{-1}}^2}{\inner*{y}{s}^2}
    + \frac{\norm{s}_G^2}{\inner*{y}{s}}
    + \log \frac{\inner*{y}{s}}{\norm{s}_B^2}.
    \label{eq:general-reverse-logdet-difference}
  \end{align}
\end{lemma}

\begin{proof}
  The definition of $D$ in \cref{eq:intro-logdet-divergence} gives
  \begin{align}
    D(B_+, G) - D(B, G)
    =
    \tr \prn*{G^{-1} (B_+ - B)}
    - \log \frac{\det B_+}{\det B}.
  \end{align}
  Plugging \cref{eq:bfgs-update,eq:bfgs-determinant-identity} into the right-hand side and using the cyclic property of the trace proves \cref{eq:general-forward-logdet-difference}.

  Similarly, the definition of $D$ in \cref{eq:intro-logdet-divergence} gives
  \begin{align}
    D(G, B_+) - D(G, B)
    =
    \tr \prn*{(B_+^{-1} - B^{-1}) G}
    + \log \frac{\det B_+}{\det B}.
    \label{eq:proof-reverse-logdet-difference}
  \end{align}
  Expanding \cref{eq:H-formula}, we obtain
  \begin{align}
    B_+^{-1} - B^{-1}
    =
    - \frac{s y^\top B^{-1} + B^{-1} y s^\top}{\inner*{y}{s}}
    + \frac{\norm{y}_{B^{-1}}^2}{\inner*{y}{s}^2} s s^\top
    + \frac{s s^\top}{\inner*{y}{s}}.
  \end{align}
  Substituting this equation and \cref{eq:bfgs-determinant-identity} into \cref{eq:proof-reverse-logdet-difference} and using the cyclic property of the trace completes the proof.
\end{proof}

\section{Optimal curvature pair for BFGS}
\label{sec:optimal-curvature-pair}

This section presents a closed-form solution that is optimal for both problems~\cref{eq:intro-forward-problem,eq:intro-reverse-problem}.
Given $B, G \in \pd^n$, these problems seek a curvature pair $(s, y)$ such that the BFGS update of $B$ is as close as possible to the target matrix $G$.
Although quasi-Newton methods typically aim to make the Hessian approximation $B$ close to $G = \nabla^2 f(x_{k+1})$, the results in this section apply to any $G \in \pd^n$ and do not require it to be a Hessian.

\subsection{Optimal $y$ for fixed $s$}
We first fix $s \in \R^n$ and optimize over $y \in \R^n$.

\begin{lemma}
  \label{lem:optimal-y-for-fixed-s}
  Let $B, G \in \pd^n$ and $s \in \R^n \setminus \set{\0}$.
  Consider the following two optimization problems:
  \begin{align}
    \min_{y \in \R^n}\;
    D \prn*{\BFGS(B, s, y),\, G}
    \quad
    \text{subject to } \inner*{y}{s} > 0,
    \label{eq:forward-logdet-problem-fixed-s}\\
    \min_{y \in \R^n}\;
    D \prn*{G,\, \BFGS(B, s, y)}
    \quad
    \text{subject to } \inner*{y}{s} > 0.
    \label{eq:reverse-logdet-problem-fixed-s}
  \end{align}
  Then $y = G s$ is an optimal solution to both problems.
\end{lemma}
\begin{proof}
  Let $B_+ \coloneqq \BFGS(B, s, y)$.
  Equation~\cref{eq:general-forward-logdet-difference} can be rewritten as follows:
  \begin{align}
    &\mathInd
    D(B_+, G) - D(B, G)\\
    &=
    1
    - \frac{\norm{B s}_{G^{-1}}^2}{\norm{s}_B^2}
    - \log \frac{\norm{s}_G^2}{\norm{s}_B^2}
    + \prn[\bigg]{
      \underbrace{
        \frac{\norm{y}_{G^{-1}}^2}{\inner*{y}{s}}
        - \frac{\inner*{y}{s}}{\norm{s}_G^2}
      }_{\text{(A)}}
    }
    + \prn[\bigg]{
      \underbrace{
        \frac{\inner*{y}{s}}{\norm{s}_G^2}
        - 1
        - \log \frac{\inner*{y}{s}}{\norm{s}_G^2}
      }_{\text{(B)}}
    }.
  \end{align}
  The Cauchy--Schwarz inequality $\norm{y}_{G^{-1}} \norm{s}_G \geq \inner*{y}{s}$ implies $\text{(A)} \geq 0$, while $\log t \leq t - 1$ implies $\text{(B)} \geq 0$.
  We have $\text{(A)} = \text{(B)} = 0$ at $y = G s$, and the remaining terms are independent of $y$.
  Thus, $y = G s$ is an optimal solution to \cref{eq:forward-logdet-problem-fixed-s}.

  Equation~\cref{eq:general-reverse-logdet-difference} can be rewritten as follows:
  \begin{align}
    &\mathInd
    D(G, B_+) - D(G, B)\\
    &=
    1
    - \frac{\norm{G s}_{B^{-1}}^2}{\norm{s}_G^2}
    + \log \frac{\norm{s}_G^2}{\norm{s}_B^2}
    + {\underbrace{
      \norm*{
        \frac{\norm{s}_G}{\inner*{y}{s}} y
        - \frac{G s}{\norm{s}_G}
      }_{B^{-1}}^2
    }_{\text{(C)}}}
    + \prn[\bigg]{
      \underbrace{
        \frac{\norm{s}_G^2}{\inner*{y}{s}}
        - 1
        - \log \frac{\norm{s}_G^2}{\inner*{y}{s}}
      }_{\text{(D)}}
    }.
    \label{eq:rev-div-diff-decomposition}
  \end{align}
  Clearly, $\text{(C)} \geq 0$, while $\log t \leq t - 1$ implies $\text{(D)} \geq 0$.
  We have $\text{(C)} = \text{(D)} = 0$ at $y = G s$, and the remaining terms are independent of $y$, which completes the proof.
\end{proof}

\subsection{Optimal curvature pair}
Since \cref{lem:optimal-y-for-fixed-s} shows that $y = G s$ is optimal for every fixed $s$, we set $y = G s$ throughout the remainder of this section.
Let
\begin{equation}
  B_+
  \coloneqq
  \BFGS(B, s, G s).
  \label{eq:def-B-plus-Gs}
\end{equation}
By \cref{eq:def-divergence}, both $D(B_+, G)$ and $D(G, B_+)$ depend only on the eigenvalues of $B_+^{-1} G$.
The following lemma bounds these eigenvalues in terms of those of $B^{-1} G$.
This lemma is the case $\theta = \gamma = 1$ of \citep[Theorem~4]{oren1974self}, which states the result in a different form.
For completeness, we give a short proof.
Recall that $\lambda_i(\cdot)$ denotes the $i$th smallest eigenvalue of a matrix.

\begin{lemma}
  \label{lem:eigenvalue-interlacing}
  Let $B, G \in \pd^n$ and $s \in \R^n \setminus \set{\0}$.
  Define $B_+$ by \cref{eq:def-B-plus-Gs}.
  Then the eigenvalues of $B_+^{-1} G$ consist of $1, \nu_1, \dots, \nu_{n-1}$, where
  \begin{equation}
    \nu_i \in [\lambda_i(B^{-1} G), \lambda_{i+1}(B^{-1} G)]
    \quad\text{for $1 \leq i \leq n - 1$}.
  \end{equation}
\end{lemma}
\begin{proof}
  Let $w \coloneqq G^{1/2} s \in \R^n$, and define $A, A_+ \in \pd^n$ and $P \in \R^{n \times n}$ by
  \begin{align}
    A
    \coloneqq
    G^{1/2} B^{-1} G^{1/2},
    \quad
    A_+
    \coloneqq
    G^{1/2} B_+^{-1} G^{1/2},
    \quad
    P
    \coloneqq
    I - \frac{w w^\top}{\norm{w}^2}.
  \end{align}
  The eigenvalues of $A$ and $A_+$ coincide with those of $B^{-1} G$ and $B_+^{-1} G$, respectively.
  Substituting $y = G s$ into \cref{eq:H-formula} and multiplying the result by $G^{1/2}$ from both sides gives $A_+ = P A P + I - P$.
  Let $Q \in \R^{n \times (n - 1)}$ have orthonormal columns satisfying $Q^\top w = \0$.
  Since $P w = \0$ and $P Q = Q$, we have $A_+ w = w$ and $Q^\top A_+ Q = Q^\top A Q$.
  Since $A_+$ is symmetric, its eigenvalues consist of $1$ and the eigenvalues $\nu_1 \leq \dots \leq \nu_{n-1}$ of $Q^\top A Q$.
  The Poincar\'e separation theorem~\citep[Corollary~4.3.37]{horn2013matrix} gives $\lambda_i(B^{-1} G) \leq \nu_i \leq \lambda_{i+1}(B^{-1} G)$ for $1 \leq i \leq n - 1$, which completes the proof.
\end{proof}

To optimize over $s$, let us consider a generalized eigendecomposition of the pair $(G, B)$, or equivalently, an eigendecomposition of $B^{-1} G$.
Specifically, let $V = \begin{bmatrix}v_1, \ldots, v_n\end{bmatrix} \in \R^{n \times n}$ be a generalized eigenbasis such that
\begin{align}
  G V
  =
  B V \Lambda,
  \qquad
  V^\top B V
  =
  I,
  \qquad
  V^\top G V
  =
  \Lambda
  \coloneqq
  \diag \prn*{\lambda_1, \ldots, \lambda_n},
  \label{eq:geig-decomposition}
\end{align}
where, for brevity, we write $\lambda_i \coloneqq \lambda_i(B^{-1} G)$ for $i = 1, \ldots, n$.
The following lemma shows that, for a particular choice of $s \in \R^n$, the update~\cref{eq:def-B-plus-Gs} moves the smallest eigenvalue $\lambda_1$ to $1$ if $\lambda_1 < 1$, moves the largest eigenvalue $\lambda_n$ to $1$ if $\lambda_n > 1$, and leaves the other eigenvalues unchanged.
\Cref{thm:optimal-curvature-pair} then shows that the resulting curvature pair $(s, G s)$ is optimal for both problems~\cref{eq:intro-forward-problem,eq:intro-reverse-problem}.
Let $\brk*{t}_+ \coloneqq \max \set*{t, 0}$ for $t \in \R$.

\begin{lemma}
  \label{lem:exact-curvature-spectrum}
  Suppose that $B, G \in \pd^n$ and $B \neq G$.
  For
  \begin{equation}
    s
    =
    \sqrt{\brk*{\lambda_1^{-1} - 1}_+}\, v_1
    +
    \sqrt{\brk*{1 - \lambda_n^{-1}}_+}\, v_n,
    \label{eq:optimal-s}
  \end{equation}
  define $B_+$ by \cref{eq:def-B-plus-Gs}.
  Then the eigenvalues of $B_+^{-1} G$ consist of
  \begin{equation}
    \max \set*{\lambda_1, 1},\,
    \lambda_2,
    \lambda_3,
    \ldots,
    \lambda_{n-1},\,
    \min \set*{\lambda_n, 1}.
    \label{eq:exact-curvature-spectrum}
  \end{equation}
\end{lemma}

\begin{proof}
  Since $B \neq G$, we have $(\lambda_1, \lambda_n) \neq (1, 1)$, and hence $s \neq \0$.
  Substituting $y = Gs$ into \cref{eq:bfgs-update} gives
  \begin{equation}
    B_+
    =
    B - \frac{B s s^\top B}{\norm{s}_B^2} + \frac{G s s^\top G}{\norm{s}_G^2}.
    \label{eq:bfgs-update-with-Gs}
  \end{equation}
  The secant equation gives $B_+ s = G s$, and hence $1$ is an eigenvalue of $B_+^{-1} G$.

  By the decomposition in \cref{eq:geig-decomposition}, the vectors $v_1,\dots,v_n$ are both $B$-orthogonal and $G$-orthogonal.
  Since $s \in \Span \set{v_1, v_n}$, we have $s^\top B v_i = 0$ and $s^\top G v_i = 0$ for $2 \leq i \leq n - 1$.
  Using this orthogonality in \cref{eq:bfgs-update-with-Gs} gives $B_+ v_i = B v_i$, and hence $G v_i = \lambda_i B v_i = \lambda_i B_+ v_i$.
  This implies that $\lambda_2, \ldots, \lambda_{n-1}$ are also eigenvalues of $B_+^{-1} G$.

  To determine the remaining eigenvalue of $B_+^{-1} G$, we compute its determinant:
  \begin{equation}
    \det(B_+^{-1} G)
    =
    \frac{\det B}{\det B_+}
    \det(B^{-1} G)
    =
    \frac{\norm{s}_B^2}{\norm{s}_G^2} \det (B^{-1} G)
    =
    \frac{\norm{s}_B^2}{\norm{s}_G^2} \prod_{i = 1}^n \lambda_i,
  \end{equation}
  where the second equality follows from \cref{eq:bfgs-determinant-identity} with $y = G s$.
  Since this determinant is the product of the eigenvalues $1, \lambda_2, \dots, \lambda_{n-1}$ and the remaining one, the remaining eigenvalue is $\lambda_1 \lambda_n \frac{\norm{s}_B^2}{\norm{s}_G^2}$.
  We compute this value by using the definition of $s$ in \cref{eq:optimal-s} and the decomposition in \cref{eq:geig-decomposition}.

  If $\lambda_n \leq 1$, we have $s = \alpha v_1$ for some $\alpha > 0$.
  Then $\frac{\norm{s}_B^2}{\norm{s}_G^2} = \lambda_1^{-1}$, and the remaining eigenvalue is $\lambda_n$.
  If $\lambda_1 \geq 1$, we have $s = \alpha v_n$ for some $\alpha > 0$.
  Then $\frac{\norm{s}_B^2}{\norm{s}_G^2} = \lambda_n^{-1}$, and the remaining eigenvalue is $\lambda_1$.
  If $\lambda_1 < 1 < \lambda_n$, we have
  \begin{align}
    \norm{s}_B^2
    &=
    (\lambda_1^{-1} - 1) + (1 - \lambda_n^{-1})
    = \lambda_1^{-1} - \lambda_n^{-1},\\
    \norm{s}_G^2
    &=
    \lambda_1 (\lambda_1^{-1} - 1) + \lambda_n (1 - \lambda_n^{-1})
    =
    \lambda_n - \lambda_1,
  \end{align}
  and hence $\frac{\norm{s}_B^2}{\norm{s}_G^2} = \lambda_1^{-1} \lambda_n^{-1}$.
  Then the remaining eigenvalue is $1$.
  In all cases, the eigenvalues of $B_+^{-1} G$ are given by \cref{eq:exact-curvature-spectrum}, which completes the proof.
\end{proof}

\begin{theorem}
  \label{thm:optimal-curvature-pair}
  Suppose that $B, G \in \pd^n$ and $B \neq G$.
  Define $s$ by \cref{eq:optimal-s} and let $y = G s$.
  Then $(s, y)$ is an optimal solution to both problems~\cref{eq:intro-forward-problem,eq:intro-reverse-problem}.
\end{theorem}

\begin{proof}
  Using the expression for $D$ in \cref{eq:def-divergence} and \cref{lem:eigenvalue-interlacing}, we have the following lower bound on the objective value of \cref{eq:intro-reverse-problem}:
  \begin{equation}
    D(G, B_+)
    =
    \sum_{i = 1}^n \phi(\lambda_i(B_+^{-1} G))
    =
    \phi(1) + \sum_{i = 1}^{n-1} \phi(\nu_i)
    \geq
    \sum_{i = 1}^{n-1} \min_{\nu \in [\lambda_i, \lambda_{i+1}]} \phi(\nu),
  \end{equation}
  where we used $\phi(1) = 0$.
  We show that the choice of $s$ in \cref{lem:exact-curvature-spectrum} achieves this lower bound.
  Note that $\phi$ is decreasing on $(0, 1]$ and increasing on $[1, \infty)$.

  If $\lambda_n \leq 1$, the lower bound is achieved at $(\nu_1, \dots, \nu_{n-1}) = (\lambda_2, \dots, \lambda_n)$.
  Then the eigenvalues of $B_+^{-1} G$ are $1, \lambda_2, \dots, \lambda_n$, which agrees with \cref{eq:exact-curvature-spectrum}.
  The case $\lambda_1 \geq 1$ is analogous and is omitted.

  If $\lambda_1 < 1 < \lambda_n$, the lower bound is achieved at $(\nu_1, \dots, \nu_{n-1}) = (\lambda_2, \dots, \lambda_p, 1, \lambda_{p+1}, \dots, \lambda_{n-1})$, where $p$ is the index such that $\lambda_p \leq 1 < \lambda_{p+1}$.
  Then the eigenvalues of $B_+^{-1} G$ are $1, 1, \lambda_2, \dots, \lambda_{n-1}$, which agrees with \cref{eq:exact-curvature-spectrum}.
  We have proved the optimality for the problem~\cref{eq:intro-reverse-problem}.

  For \cref{eq:intro-forward-problem}, the expression~\cref{eq:def-divergence} gives $D(B_+, G) = \sum_{i=1}^n \psi(\lambda_i(B_+^{-1} G))$, where $\psi(t) \coloneqq \phi(t^{-1})$.
  Since $\psi(1) = 0$ and $\psi$ has the same monotonicity as $\phi$, the same argument establishes the optimality for the problem~\cref{eq:intro-forward-problem}.
\end{proof}

\Cref{thm:optimal-curvature-pair} assumes that $B \neq G$.
When $B = G$, no BFGS update is needed.

\section{Algorithm}
\label{sec:algorithm}

Based on the optimal curvature pair derived in the previous section, we present a variant of the BFGS method in \cref{alg:proposed-bfgs}.
The algorithm generates iterates $(x_k)_{k \in \N}$ and Hessian approximations $(B_k)_{k \in \N}$.
Throughout the remainder of the paper, we use the following notation:
\begin{equation}
  g_k
  \coloneqq
  \nabla f(x_k),
  \qquad
  G_k
  \coloneqq
  \nabla^2 f(x_k).
\end{equation}
The initial matrix $B_0$ in \cref{alg:proposed-bfgs} can be any matrix with $\mu I \preceq B_0 \preceq L I$; for example, $B_0 = \frac{\norm{g_0}_{G_0}^2}{\norm{g_0}^2} I$ satisfies this condition by \cref{asm:function-hessian-bounds}.
With this choice, \cref{alg:proposed-bfgs} requires no prior knowledge of problem-dependent constants such as $\mu$, $L$, and $M$.

\subsection{Update of iterates}
\label{sec:gd-bfgs-steps}
In addition to the BFGS step, the proposed algorithm uses a gradient descent (GD) step as a safeguard, which is taken only when the BFGS step fails to decrease $f$ sufficiently.

The GD step updates $x_k$ by $x_{k+1} = x_k - \eta g_k$.
The step size $\eta > 0$ is chosen by a standard backtracking line search with the Armijo condition
\begin{equation}
  f(x_k - \eta g_k) - f(x_k)
  \leq
  - \frac{\eta}{2} \norm{g_k}^2.
  \label{eq:armijo-condition}
\end{equation}
The standard Taylor-type bound from \cref{asm:function-hessian-bounds} gives
\begin{equation}
  f(x_k - \eta g_k) - f(x_k)
  \leq
  \inner*{g_k}{-\eta g_k} + \frac{L}{2} \norm{-\eta g_k}^2
  =
  - \frac{\eta (2 - L \eta)}{2} \norm{g_k}^2,
\end{equation}
and hence $\eta \leq \frac{1}{L}$ ensures that \cref{eq:armijo-condition} holds.
The line search starts from $\eta = \frac{\norm{g_k}^2}{\norm{g_k}_{G_k}^2}$, which is at least $\frac{1}{L}$ by \cref{asm:function-hessian-bounds}, and halves $\eta$ until \cref{eq:armijo-condition} holds; hence the accepted step size satisfies $\eta \geq \frac{1}{2 L}$.
Plugging this lower bound into \cref{eq:armijo-condition} shows that the accepted GD step satisfies
\begin{equation}
  f(x_{k+1}) - f(x_k)
  \leq
  - \frac{\norm{g_k}^2}{4 L}.
  \label{eq:sufficient-decrease}
\end{equation}

The BFGS step updates $x_k$ by $x_{k+1} = x_k - B_k^{-1} g_k$; this step is accepted if
\begin{equation}
  f(x_k - B_k^{-1} g_k) - f(x_k)
  \leq
  - \frac{\norm{g_k}^4}{4 \norm{g_k}_{G_k}^2}.
  \label{eq:bfgs-step-acceptance}
\end{equation}
Since $G_k \preceq L I$ from \cref{asm:function-hessian-bounds}, the right-hand side of \cref{eq:bfgs-step-acceptance} is at most $- \frac{\norm{g_k}^2}{4 L}$, and hence an accepted BFGS step also satisfies \cref{eq:sufficient-decrease}.
Thus \cref{eq:sufficient-decrease} holds at every iteration, which yields global linear convergence (\cref{lem:global-linear-convergence}), while the BFGS step is accepted for all sufficiently large $k$ (\cref{lem:Phi-is-small-for-large-k,lem:bfgs-step-acceptance}).

\begin{algorithm}[tbp]
  \caption{Proposed BFGS method with a GD safeguard}
  \label{alg:proposed-bfgs}
  \begin{algorithmic}[1]
    \Require{$x_0 \in \R^n$}
    \State Initialize $B_0 \in \pd^n$ so that $\mu I \preceq B_0 \preceq L I$
    \Comment e.g., $B_0 = \frac{\norm{g_0}_{G_0}^2}{\norm{g_0}^2} I$
    \For{$k = 0, 1, \ldots$}
      \If{\cref{eq:bfgs-step-acceptance} holds}
        \State $x_{k+1} = x_k - B_k^{-1} g_k$
      \Else
        \State $\eta \gets \norm{g_k}^2 / \norm{g_k}_{G_k}^2$
        \While{\cref{eq:armijo-condition} fails}
          \State $\eta \gets \eta / 2$
        \EndWhile
        \State $x_{k+1} = x_k - \eta g_k$
      \EndIf
      \State Compute $(\hat \lambda_1, \hat v_1)$ and $(\hat \lambda_n, \hat v_n)$ satisfying \cref{con:inexact-pairs} for $(B, G) = (B_k, G_{k+1})$
      \State Set $s$ by \cref{eq:def-s-alg}
      \State $B_{k+1} = \BFGS(B_k, s, G_{k+1} s)$
      \Comment $B_{k+1} = B_k$ if $s = \0$
    \EndFor
  \end{algorithmic}
\end{algorithm}

\subsection{Update of Hessian approximations}
We aim to update the Hessian approximation so that $B_{k+1}$ is as close as possible to $G_{k+1}$.
The optimal curvature pair given in \cref{thm:optimal-curvature-pair} with $(B, G) = (B_k, G_{k+1})$ is determined by the extreme generalized eigenpairs $(\lambda_1, v_1)$ and $(\lambda_n, v_n)$.
To reduce the computational cost, \cref{alg:proposed-bfgs} replaces these generalized eigenpairs with approximations.
Specifically, we set
\begin{equation}
  s
  =
  \sqrt{\brk{\hat \lambda_1^{-1} - 1}_+}\, \hat v_1
  + \sqrt{\brk{1 - \hat \lambda_n^{-1}}_+}\, \hat v_n,
  \label{eq:def-s-alg}
\end{equation}
where $(\hat \lambda_1, \hat v_1)$ and $(\hat \lambda_n, \hat v_n)$ satisfy the following condition with $(B, G) = (B_k, G_{k+1})$.
\begin{condition}
  \label{con:inexact-pairs}
  Fix a constant $\epsilon \in [0, \frac{1}{2})$, and let $\lambda_i \coloneqq \lambda_i (B^{-1} G)$ for $i \in \set{1, n}$.
  \begin{enumincond}
    \item \label{con:inexact-pairs-b-orthonormality}
    $\begin{bmatrix}\hat v_1, \hat v_n\end{bmatrix}^\top B \begin{bmatrix}\hat v_1, \hat v_n\end{bmatrix} = I \in \R^{2 \times 2}$.
    \item \label{con:inexact-pairs-g-orthogonality}
    $\begin{bmatrix}\hat v_1, \hat v_n\end{bmatrix}^\top G \begin{bmatrix}\hat v_1, \hat v_n\end{bmatrix} = \diag (\hat \lambda_1, \hat \lambda_n)$.
    \item \label{con:inexact-pairs-accuracy}
    $\max \set{\hat \lambda_1 - \lambda_1, \lambda_n - \hat \lambda_n} \leq \epsilon (\lambda_n - \lambda_1)$.
  \end{enumincond}
\end{condition}

\Cref{con:inexact-pairs-b-orthonormality,con:inexact-pairs-g-orthogonality} correspond to the second and third equations in \cref{eq:geig-decomposition}, respectively.
These conditions imply
\begin{equation}
  \hat \lambda_1 = \frac{\norm{\hat v_1}_G^2}{\norm{\hat v_1}_B^2},\qquad
  \hat \lambda_n = \frac{\norm{\hat v_n}_G^2}{\norm{\hat v_n}_B^2},
\end{equation}
and hence $\hat \lambda_1, \hat \lambda_n \in [\lambda_1, \lambda_n]$, since generalized Rayleigh quotients lie between the smallest and largest generalized eigenvalues.
Combining \cref{con:inexact-pairs-accuracy} with $\hat \lambda_1, \hat \lambda_n \in [\lambda_1, \lambda_n]$ yields
\begin{equation}
  \lambda_1
  \leq
  \hat \lambda_1
  \leq
  \lambda_1 + \epsilon (\lambda_n - \lambda_1)
  \leq
  \frac{\lambda_1 + \lambda_n}{2}
  \leq
  \lambda_n - \epsilon (\lambda_n - \lambda_1)
  \leq
  \hat \lambda_n
  \leq
  \lambda_n,
  \label{eq:lam-lamhat-inequality-chain}
\end{equation}
where the two inequalities involving $\frac{\lambda_1 + \lambda_n}{2}$ follow from $\epsilon \in [0, \frac{1}{2})$.
In particular, we have $\hat \lambda_1 \leq \hat \lambda_n$.
When $\epsilon = 0$, the approximate eigenpairs are exact since $\hat \lambda_1 = \lambda_1$ and $\hat \lambda_n = \lambda_n$.

If the vector $s$ defined by \cref{eq:def-s-alg} is nonzero, we update $B_k$ by setting $B_{k+1} = \BFGS(B_k, s, G_{k+1} s)$.
If $s = \0$, then the definition of $s$ gives $\hat \lambda_1 \geq 1$ and $\hat \lambda_n \leq 1$, and hence $\hat \lambda_1 = \hat \lambda_n = 1$.
Plugging this into \cref{eq:lam-lamhat-inequality-chain} yields $\lambda_1 = \lambda_n = 1$, and hence $B_k = G_{k+1}$; in this case, no update is needed, and we set $B_{k+1} = B_k$.

\subsection{Lanczos method for approximate generalized eigenpairs}

For $B, G \in \pd^n$, this subsection presents a method for computing $(\hat \lambda_1, \hat v_1)$ and $(\hat \lambda_n, \hat v_n)$ such that \cref{con:inexact-pairs} holds.
The matrix $B^{-1} G$ is self-adjoint in the $B$-inner product because
\begin{equation}
  \inner{u}{B^{-1} G v}_B
  =
  \inner{u}{v}_G
  =
  \inner{B^{-1} G u}{v}_B
  \label{eq:b-self-adjoint}
\end{equation}
for all $u, v \in \R^n$.
Its extreme eigenpairs can therefore be approximated by the Lanczos method (see, e.g., \citep[Algorithm~6.5]{saad2011numerical}), as described in \cref{alg:b-lanczos}.
To run \cref{alg:b-lanczos} efficiently, we maintain a factorization $B^{-1} = F^\top F$ with $F \in \R^{n \times n}$.
When $B$ is updated by the BFGS formula~\cref{eq:bfgs-update}, the factor $F$ can be updated in $\O(n^2)$ arithmetic operations \citep[Proposition~16]{lin2022explicit}.

\begin{algorithm}[t]
  \caption{Lanczos method for approximate generalized eigenpairs}
  \label{alg:b-lanczos}
  \begin{algorithmic}[1]
    \Require{$B, G \in \pd^n$ and $m \in \set*{2, \dots, n}$}
    \State $q_0 = \0$,\, $\beta_1 = 0$
    \State Sample $u \in \Set*{x \in \R^n}{\norm{x} = 1}$ uniformly at random \label{alg-line:b-lanczos-u}
    \State $q_1 = F^\top u \in \R^n$, where $F \in \R^{n \times n}$ satisfies $F^\top F = B^{-1}$
    \For{$i = 1, \ldots, m$}
      \State{%
        $\alpha_i = \norm{q_i}_G^2$,\,
        $r \gets B^{-1} G q_i - \alpha_i q_i - \beta_i q_{i-1}$,\,
        $\beta_{i+1} = \norm{r}_B$
      }
      \If{$\beta_{i+1} = 0$}
        \State $m \gets i$
        \State \Break
      \EndIf
      \State $q_{i+1} = r / \beta_{i+1}$
    \EndFor
    \State{%
      Let $Q = \begin{bmatrix}q_1, \ldots, q_m \end{bmatrix} \in \R^{n \times m}$, and let $T \in \R^{m \times m}$ be the symmetric tridiagonal matrix with diagonal entries $\alpha_1, \ldots, \alpha_m$ and off-diagonal entries $\beta_2, \ldots, \beta_m$
      \label{alg-line:b-lanczos-qt}
    }
    \State Compute the extreme eigenpairs $(\theta_1, z_1)$ and $(\theta_m, z_m)$ of $T$ with $\norm{z_1} = \norm{z_m} = 1$ \label{alg-line:b-lanczos-eig}
    \State \Return{$(\hat \lambda_1, \hat v_1) = (\theta_1, Q z_1)$ and $(\hat \lambda_n, \hat v_n) = (\theta_m, Q z_m)$}
  \end{algorithmic}
\end{algorithm}

The following proposition shows that \cref{alg:b-lanczos} computes approximate eigenpairs satisfying \cref{con:inexact-pairs} with high probability.
This result follows almost immediately from classical results on the Lanczos method~\citep{kuczynski1992estimating,saad2011numerical}.
\begin{proposition}
  \label{prop:random-start-lanczos}
  Suppose that $\lambda_1 < \lambda_n$.
  Let $\epsilon \in (0, \frac{1}{2})$ and $\delta \in (0, 1)$.
  The output of \cref{alg:b-lanczos} with
  \begin{equation}
    m
    \geq
    \frac{1}{2} + \frac{1}{2 \sqrt{\epsilon}} \log \prn*{\frac{4 \sqrt{n}}{\delta}}
    \label{eq:lanczos-iteration-count}
  \end{equation}
  satisfies \cref{con:inexact-pairs} with probability at least $1 - \delta$.
\end{proposition}

\begin{proof}
  Under the isometry $q \mapsto F^{-\top} q$, \cref{alg:b-lanczos} is the standard Lanczos method applied to $A \coloneqq F G F^\top \in \pd^n$ with the initial vector $u$ sampled in \cref{alg-line:b-lanczos-u}.
  Hence the matrices $Q$ and $T$ defined in \cref{alg-line:b-lanczos-qt} satisfy $Q^\top B Q = I$ and $Q^\top G Q = T$ \citep[Propositions~6.5 and 6.6 and Theorem~6.2]{saad2011numerical}.
  Since $z_1$ and $z_m$ in \cref{alg-line:b-lanczos-eig} are orthonormal eigenvectors of $T$, the output satisfies \cref{con:inexact-pairs-b-orthonormality,con:inexact-pairs-g-orthogonality}.

  Applying the random-start bound~\citep[Theorem~4.2(a) and Remark~7.5]{kuczynski1992estimating} to $A$ yields
  \begin{align}
    \pr{\lambda_n - \hat \lambda_n > \epsilon (\lambda_n - \lambda_1)}
    \leq
    1.648 \sqrt{n} \e^{-(2m - 1) \sqrt{\epsilon}}
    \leq
    1.648 \sqrt{n} \cdot \frac{\delta}{4 \sqrt{n}}
    \leq
    \frac{\delta}{2},
  \end{align}
  where the second inequality uses \cref{eq:lanczos-iteration-count}.
  The bound $\pr{\hat \lambda_1 - \lambda_1 > \epsilon (\lambda_n - \lambda_1)} \leq \frac{\delta}{2}$ is obtained in a similar manner by considering $-A$ instead of $A$.
  By the union bound, \cref{con:inexact-pairs-accuracy} holds with probability at least $1 - \delta$, which completes the proof.
\end{proof}

Each iteration of \cref{alg:b-lanczos} requires one Hessian-vector product $G q_i$ and $\O(n^2)$ arithmetic operations, and \cref{eq:lanczos-iteration-count} shows that $m = \O(\log(n / \delta))$ iterations suffice for fixed $\epsilon$.

\section{Superlinear convergence with inexact curvature pairs}
\label{sec:global-superlinear-convergence}

This section proves superlinear convergence of the iterates $(x_k)_{k \in \N}$ generated by \cref{alg:proposed-bfgs} under \cref{asm:function}.
Throughout this section, $\epsilon \in [0, \frac{1}{2})$ denotes the accuracy in \cref{con:inexact-pairs}.
If $g_k = \0$ for some $k \in \N$, strong convexity gives $x_k = x^*$; this finite-termination case is omitted below.
For notational simplicity, let
\begin{equation}
  \Delta_k \coloneqq \sqrt{\frac{2}{\mu}\prn*{f(x_k) - f_*}}.
  \label{eq:def-Delta}
\end{equation}

\subsection{Linear convergence}
We first establish linear convergence of $\Delta_k$.
Since \cref{eq:sufficient-decrease} holds for all $k \in \N$, the following result can be proved by a standard argument.
\begin{lemma}
  \label{lem:global-linear-convergence}
  Suppose that \cref{asm:function-hessian-bounds} holds.
  For all $k \in \N$, we have
  \begin{equation}
    \Delta_{k+1}
    \leq
    \prn*{1 - \frac{1}{4 \kappa}} \Delta_k.
    \label{eq:global-linear-convergence}
  \end{equation}
\end{lemma}
\begin{proof}
  Combining \cref{eq:sufficient-decrease} with the Polyak--\L{}ojasiewicz inequality $f(x_k) - f_* \leq \frac{1}{2 \mu} \norm{g_k}^2$ yields
  \begin{equation}
    f(x_{k+1}) - f(x_k)
    \leq
    - \frac{\norm{g_k}^2}{4 L}
    \leq
    - \frac{\mu}{2 L} \prn*{f(x_k) - f_*}.
  \end{equation}
  Rewriting this inequality in terms of $\Delta_k$ and $\kappa$ gives
  \begin{equation}
    \Delta_{k+1}^2
    \leq
    \prn*{1 - \frac{1}{2 \kappa}} \Delta_k^2
    \leq
    \prn*{1 - \frac{1}{2 \kappa} + \frac{1}{16 \kappa^2}} \Delta_k^2
    =
    \prn*{1 - \frac{1}{4 \kappa}}^2 \Delta_k^2,
  \end{equation}
  which completes the proof.
\end{proof}

Since $\frac{\mu}{2} \norm{x_k - x^*}^2 \leq f(x_k) - f_*$ from \cref{asm:function-hessian-bounds}, we have
\begin{align}
  \norm{x_k - x^*}
  &\leq
  \Delta_k,
  \label{eq:xk-xstar-dist-bound-Delta}\\
  \norm{x_{k+1} - x_k}
  &\leq
  \norm{x_{k+1} - x^*} + \norm{x_k - x^*}
  \leq
  \Delta_{k+1} + \Delta_k
  \leq
  2 \Delta_k,
  \label{eq:distance-step-bounds}
\end{align}
where the last inequality follows from \cref{lem:global-linear-convergence}.
These bounds will be used in the subsequent proof of superlinear convergence.

\subsection{Preliminaries for superlinear convergence}
This subsection establishes relative Hessian bounds and uses them to relate $\Delta_k$ and $\Delta_{k+1}$ to $\norm{x_k - x^*}_{G_k}$ and $\norm{x_{k+1} - x^*}_{G_k}$, respectively.

\Cref{asm:function} implies the following relative Hessian bound for all $x, y \in \R^n$:
\begin{equation}
  \prn*{1 + \frac{M}{\mu}\norm{y - x}}^{-1}
  \nabla^2 f(x)
  \preceq
  \nabla^2 f(y)
  \preceq
  \prn*{1 + \frac{M}{\mu}\norm{y - x}}
  \nabla^2 f(x).
  \label{eq:relative-hessian-bound}
\end{equation}
Indeed, the assumption implies $\nabla^2 f(y) \preceq \nabla^2 f(x) + M \norm{y - x} I \preceq \nabla^2 f(x) + \frac{M}{\mu} \norm{y - x} \nabla^2 f(x)$, which proves the upper bound.
The lower bound follows by interchanging $x$ and $y$.

Let $t \in [0, 1]$.
We apply \cref{eq:relative-hessian-bound} with $(x, y) = (x_k, (1 - t) x^* + t x_k)$.
With this choice, we have $\norm{y - x} = (1 - t) \norm{x_k - x^*} \leq \Delta_k$ by \cref{eq:xk-xstar-dist-bound-Delta}, and hence
\begin{equation}
  \prn*{1 + \frac{M}{\mu} \Delta_k}^{-1} G_k
  \preceq
  \nabla^2 f \prn[\big]{(1 - t) x^* + t x_k}
  \preceq
  \prn*{1 + \frac{M}{\mu} \Delta_k} G_k.
\end{equation}
We also apply \cref{eq:relative-hessian-bound} with $(x, y) = (x_k, (1 - t) x^* + t x_{k+1})$.
With this choice, we have $\norm{y - x} \leq (1 - t) \norm{x_k - x^*} + t \norm{x_{k+1} - x_k} \leq 2 \Delta_k$ by \cref{eq:xk-xstar-dist-bound-Delta,eq:distance-step-bounds}, and hence
\begin{equation}
  \prn*{1 + \frac{2 M}{\mu} \Delta_k}^{-1} G_k
  \preceq
  \nabla^2 f \prn[\big]{(1 - t) x^* + t x_{k+1}}
  \preceq
  \prn*{1 + \frac{2 M}{\mu} \Delta_k} G_k.
  \label{eq:xkp1-path-relative-hessian-bound}
\end{equation}
Note that $\frac{\mu}{2} \Delta_k^2 = f(x_k) - f_*$ and $\nabla f(x^*) = \0$.
By Taylor's theorem and the above relative Hessian bounds, we obtain
\begin{align}
  \frac{\mu}{2} \Delta_k^2
  &=
  \int_0^1 (1 - t) \norm{x_k - x^*}_{\nabla^2 f((1 - t) x^* + t x_k)}^2 \, \dd t
  \geq
  \frac{1}{2} \prn*{1 + \frac{M}{\mu} \Delta_k}^{-1} \norm{x_k - x^*}_{G_k}^2,
  \label{eq:Delta-k-Gk-bound}\\
  \frac{\mu}{2} \Delta_{k+1}^2
  &=
  \int_0^1 (1 - t) \norm{x_{k+1} - x^*}_{\nabla^2 f((1 - t) x^* + t x_{k+1})}^2 \, \dd t
  \leq
  \frac{1}{2} \prn*{1 + \frac{2 M}{\mu} \Delta_k} \norm{x_{k+1} - x^*}_{G_k}^2.
  \label{eq:Delta-kp1-Gk-bound}
\end{align}

\subsection{Potential decrease}
To measure the discrepancy between $B_k$ and $G_k$, define
\begin{equation}
  E(X, Y)
  \coloneqq
  \sum_{i = 1}^n
  \abs*{\log \lambda_i (Y^{-1} X)}
  \label{eq:def-E}
\end{equation}
for $X, Y \in \pd^n$, and let
\begin{equation}
  E_k
  \coloneqq
  E(G_k, B_k)
  =
  \sum_{i = 1}^n
  \abs*{\log \lambda_i (B_k^{-1} G_k)}.
  \label{eq:def-Ek}
\end{equation}
The definition directly shows that $E(X, Y) \geq 0$, with equality if and only if $X = Y$, and that $E(X, Y) = E(Y, X)$.
In addition, $E$ satisfies the triangle inequality $E(X, Z) \leq E(X, Y) + E(Y, Z)$~\citep[Section~5]{bhatia2003exponential}.
Hence, $E$ defines a metric on $\pd^n$, unlike the divergence used in \cref{sec:optimal-curvature-pair}.
This is why we use $E$ in the analysis below.

The following two lemmas give useful bounds on $E_k$.
Their proofs are deferred to \cref{sec:proof-E-bound,sec:proof-E-recurrence}.
\begin{lemma}
  \label{lem:E-bound}
  Suppose that \cref{asm:function-hessian-bounds} holds.
  The following holds for all $k \in \N$:
  \begin{equation}
    E_k
    \leq
    n + (k + 2 n) \log \kappa.
  \end{equation}
\end{lemma}

\begin{lemma}
  \label{lem:E-recurrence}
  Suppose that \cref{asm:function} holds.
  The following holds for all $k \in \N$:
  \begin{equation}
    E_{k+1}
    \leq
    E_k
    + \frac{2 n M}{\mu} \Delta_k
    - \frac{(1 - 2 \epsilon)^2}{6 n} \min \set*{E_k, n}.
    \label{eq:E-recurrence-bound}
  \end{equation}
\end{lemma}

Because of the additive term $\frac{2 n M}{\mu} \Delta_k$, \cref{lem:E-recurrence} alone does not imply that $E_k$ decreases, but combining it with \cref{lem:global-linear-convergence} yields a decreasing potential.
Indeed, multiplying \cref{eq:global-linear-convergence} by $\frac{8 n \kappa M}{\mu}$ and adding it to \cref{eq:E-recurrence-bound} yields
\begin{align}
  E_{k+1} + \frac{8 n \kappa M}{\mu} \Delta_{k+1}
  &\leq
  E_k
  + \frac{2 n M}{\mu} \Delta_k
  - \frac{(1 - 2 \epsilon)^2}{6 n} \min \set*{E_k, n}
  + \frac{8 n \kappa M}{\mu} \prn*{1 - \frac{1}{4 \kappa}} \Delta_k\\
  &=
  E_k + \frac{8 n \kappa M}{\mu} \Delta_k
  - \frac{(1 - 2 \epsilon)^2}{6 n} \min \set*{E_k, n}.
\end{align}
Hence, we have
\begin{equation}
  \Phi_{k+1}
  \leq
  \Phi_k
  - \frac{(1 - 2 \epsilon)^2}{6 n} \min \set*{E_k, n},
  \quad\text{where}\quad
  \Phi_k
  \coloneqq
  E_k + \frac{8 n \kappa M}{\mu} \Delta_k.
  \label{eq:def-Phi}
\end{equation}
The above inequality shows that the potential $\Phi_k$ is nonincreasing.

Using this inequality, we show that $\Phi_k$ is small for all sufficiently large $k$.
Let
\begin{align}
  \begin{alignedat}{2}
    k_1
    &\coloneqq
    \ceil*{4 \kappa \brk*{\log \prn*{\frac{48 n \kappa M}{\mu} \Delta_0}}_+},
    &\qquad
    k_2
    &\coloneqq
    \ceil*{\frac{6 (k_1 + 2 n)}{(1 - 2 \epsilon)^2}\log \kappa},\\
    k_3
    &\coloneqq
    \ceil*{\frac{6 n}{(1 - 2 \epsilon)^2}\log(6 n)},
    &\qquad
    K_1
    &\coloneqq
    k_1 + k_2 + k_3.
  \end{alignedat}
  \label{eq:def-k123-K}
\end{align}
\begin{lemma}
  \label{lem:Phi-is-small-for-large-k}
  Suppose that \cref{asm:function} holds.
  Then the following holds for all $k \geq K_1$:
  \begin{equation}
    \Phi_k
    \leq
    \frac{1}{3}.
    \label{eq:Phi-k-geq-K-bound}
  \end{equation}
\end{lemma}

\begin{proof}
  For $k \geq k_1$, we have
  \begin{equation}
    \frac{8 n \kappa M}{\mu} \Delta_k
    \leq
    \frac{8 n \kappa M}{\mu} \Delta_0 \prn*{1 - \frac{1}{4 \kappa}}^{k_1}
    \leq
    \frac{8 n \kappa M}{\mu} \Delta_0 \exp \prn*{- \frac{k_1}{4 \kappa}}
    \leq
    \frac{1}{6},
    \label{eq:Deltak1-upperbound}
  \end{equation}
  where the first inequality follows from \cref{lem:global-linear-convergence}, the second from $1 - t \leq \e^{-t}$, and the last from the definition of $k_1$.
  Thus, for $k \geq k_1$, we obtain
  \begin{equation}
     E_k
     =
     \Phi_k - \frac{8 n \kappa M}{\mu} \Delta_k
     \geq
     \Phi_k - \frac{1}{6}
     \eqqcolon a_k.
     \label{eq:proof-Ek-geq-ak}
  \end{equation}
  Combining this bound with \cref{eq:def-Phi} gives
  \begin{equation}
    a_{k+1}
    \leq
    a_k
    - \frac{(1 - 2 \epsilon)^2}{6 n}
    \min \set*{a_k, n}
    \label{eq:proof-ak-recurrence}
  \end{equation}
  for $k \geq k_1$.
  Note that $a_k = \Phi_k - \frac{1}{6}$ is nonincreasing because $\Phi_k$ is nonincreasing.

  If $a_k > n$, then \cref{eq:proof-ak-recurrence} reduces to $a_{k+1} \leq a_k - \frac{(1 - 2 \epsilon)^2}{6}$.
  Combining \cref{eq:proof-Ek-geq-ak} and \cref{lem:E-bound} with the definition of $k_2$ gives
  \begin{equation}
    a_{k_1}
    \leq
    E_{k_1}
    \leq
    n + (k_1 + 2 n) \log \kappa
    \leq
    n + \frac{(1 - 2 \epsilon)^2}{6} k_2.
  \end{equation}
  We thus have $a_k \leq n$ for $k \geq k_1 + k_2$.
  Once $a_k \leq n$, \cref{eq:proof-ak-recurrence} reduces to $a_{k+1} \leq \prn[\big]{1 - \frac{(1 - 2 \epsilon)^2}{6 n}} a_k$.
  Using $1 - t \leq \e^{-t}$ and the definition of $k_3$ gives
  \begin{equation}
    n \prn[\bigg]{1 - \frac{(1 - 2 \epsilon)^2}{6 n}}^{k_3}
    \leq
    n \exp \prn[\bigg]{- \frac{(1 - 2 \epsilon)^2}{6 n} k_3}
    \leq
    \frac{1}{6}.
  \end{equation}
  We thus have $a_k \leq \frac{1}{6}$ for $k \geq k_1 + k_2 + k_3 = K_1$.
  Using $\Phi_k = a_k + \frac{1}{6}$ completes the proof.
\end{proof}

\subsection{Superlinear convergence}
This subsection analyzes the iterations once $\Phi_k \leq \frac{1}{3}$ holds.
Let
\begin{equation}
  A_k \coloneqq G_k^{1/2} B_k^{-1} G_k^{1/2}.
\end{equation}
Since $\lambda_i(A_k) = \lambda_i(B_k^{-1} G_k)$, the definition of $E_k$ in \cref{eq:def-Ek} gives
$
  E_k
  \geq
  \max_{1 \leq i \leq n} \abs*{\log \lambda_i (A_k)}
$, and hence $\e^{-E_k} I \preceq A_k \preceq \e^{E_k} I$.
Thus, if $\Phi_k \leq \frac{1}{3}$, then $E_k \leq \frac{1}{3}$ and
\begin{equation}
  \norm{A_k} \leq \e^{E_k} \leq \frac{3}{2},\qquad
  \norm{A_k - I} \leq \e^{E_k} - 1 \leq \frac{1}{2},
  \label{eq:Ak-norm-bound}
\end{equation}
where we used $\e^{1/3} < \frac{3}{2}$.
Moreover, if $\Phi_k \leq \frac{1}{3}$, then the definition of $\Phi_k$ in \cref{eq:def-Phi} gives
\begin{equation}
  \Delta_k = \frac{\mu}{8 n \kappa M} (\Phi_k - E_k) \leq \frac{\mu}{24 n \kappa M} \leq \frac{\mu}{24 \kappa M} \leq \frac{\mu}{24 M},
  \label{eq:Deltak-bound}
\end{equation}
where we used $E_k \geq 0$, $n \geq 1$, and $\kappa \geq 1$.

The following lemma shows that the BFGS step is accepted when $\Phi_k \leq \frac{1}{3}$.
\begin{lemma}
  \label{lem:bfgs-step-acceptance}
  Suppose that \cref{asm:function} holds.
  If $\Phi_k \leq \frac{1}{3}$, then the condition~\cref{eq:bfgs-step-acceptance} for accepting the BFGS step holds.
\end{lemma}

\begin{proof}
  The standard Taylor-type bound implied by \cref{asm:function-hessian-lipschitz} gives
  \begin{equation}
    f(x_k - B_k^{-1} g_k) - f(x_k)
    \leq
    - \norm{g_k}_{B_k^{-1}}^2
    + \frac{1}{2} \norm*{B_k^{-1} g_k}_{G_k}^2
    + \frac{M}{6} \norm*{B_k^{-1} g_k}^3.
    \label{eq:taylor-bound_proof-bfgs-acceptance}
  \end{equation}
  The first two terms on the right-hand side can be bounded as follows:
  \begin{align}
    - \norm{g_k}_{B_k^{-1}}^2
    + \frac{1}{2} \norm*{B_k^{-1} g_k}_{G_k}^2
    &=
    - \norm[\big]{G_k^{-1/2} g_k}_{A_k}^2
    + \frac{1}{2} \norm[\big]{A_k G_k^{-1/2} g_k}^2\\
    &=
    \frac{1}{2} \norm[\big]{(A_k - I) G_k^{-1/2} g_k}^2
    - \frac{1}{2} \norm[\big]{G_k^{-1/2} g_k}^2
    \leq
    - \frac{3}{8} \norm{g_k}_{G_k^{-1}}^2,
    \label{eq:proof-bfgs-acceptance-12terms-bound}
  \end{align}
  where the first equality uses the definition $A_k = G_k^{1/2} B_k^{-1} G_k^{1/2}$, the second equality follows from simple algebra, and the last inequality follows from $\norm{A_k - I} \leq \frac{1}{2}$ in \cref{eq:Ak-norm-bound}.

  We next bound the last term of \cref{eq:taylor-bound_proof-bfgs-acceptance}.
  Using $\norm{A_k} \leq \frac{3}{2}$ in \cref{eq:Ak-norm-bound} and $G_k \succeq \mu I$, we have
  \begin{equation}
    \norm*{B_k^{-1} g_k}
    =
    \norm[\big]{G_k^{-1/2} A_k G_k^{-1/2} g_k}
    \leq
    \frac{3}{2 \sqrt{\mu}} \norm[\big]{G_k^{-1/2} g_k}
    =
    \frac{3}{2 \sqrt{\mu}} \norm{g_k}_{G_k^{-1}}.
  \end{equation}
  Furthermore, since $\norm{g_k} = \norm{\nabla f(x_k) - \nabla f(x^*)} \leq L \norm{x_k - x^*} \leq L \Delta_k$ by \cref{eq:xk-xstar-dist-bound-Delta}, we also have
  \begin{equation}
    \norm*{B_k^{-1} g_k}
    \leq
    \frac{3}{2 \sqrt{\mu}} \norm{g_k}_{G_k^{-1}}
    \leq
    \frac{3}{2 \mu} \norm{g_k}
    \leq
    \frac{3}{2} \kappa \Delta_k
    \leq
    \frac{\mu}{3 M},
  \end{equation}
  where the last inequality follows from \cref{eq:Deltak-bound}.
  Plugging the three bounds above into \cref{eq:taylor-bound_proof-bfgs-acceptance} yields
  \begin{equation}
    f(x_k - B_k^{-1} g_k) - f(x_k)
    \leq
    - \frac{3}{8} \norm{g_k}_{G_k^{-1}}^2
    + \frac{M}{6} \cdot \frac{\mu}{3 M} \prn*{\frac{3}{2 \sqrt{\mu}} \norm{g_k}_{G_k^{-1}}}^2
    =
    - \frac{1}{4} \norm{g_k}_{G_k^{-1}}^2.
  \end{equation}
  Combining this bound with the Cauchy--Schwarz inequality $\norm{g_k}^2 = \inner[\big]{G_k^{-1/2} g_k}{G_k^{1/2} g_k} \leq \norm{g_k}_{G_k^{-1}} \allowbreak \norm{g_k}_{G_k}$ completes the proof.
\end{proof}

The following lemma shows linear convergence of $\Phi_k$ and superlinear convergence of $\Delta_k$.
\begin{lemma}
  Suppose that \cref{asm:function} holds.
  If $\Phi_k \leq \frac{1}{3}$, then the following hold:
  \begin{align}
    \Delta_{k+1}
    &\leq
    2 \Phi_k \Delta_k,
    \label{eq:Delta-recurrence}\\
    \Phi_{k+1}
    &\leq
    \prn[\bigg]{1 - \frac{(1 - 2 \epsilon)^2}{6 n}} \Phi_k.
    \label{eq:Phi-recurrence}
  \end{align}
\end{lemma}

\begin{proof}
  Let $u_k \coloneqq x_k - x^*$.
  Since the BFGS step is accepted by \cref{lem:bfgs-step-acceptance}, we have $x_{k+1} = x_k - B_k^{-1} g_k$, which can be rewritten as
  \begin{equation}
    u_{k+1}
    =
    u_k - B_k^{-1} g_k
    =
    (I - B_k^{-1} G_k) u_k
    - B_k^{-1} (g_k - G_k u_k).
  \end{equation}
  Multiplying both sides by $G_k^{1/2}$ gives
  $
    G_k^{1/2} u_{k+1}
    =
    (I - A_k) G_k^{1/2} u_k
    - A_k G_k^{-1/2} (g_k - G_k u_k)
  $.
  Taking norms on both sides then gives
  \begin{equation}
    \norm{u_{k+1}}_{G_k}
    \leq
    \norm{I - A_k} \norm{u_k}_{G_k}
    + \norm{A_k} \norm[\big]{G_k^{-1/2}} \norm{g_k - G_k u_k}.
    \label{eq:uG-bound}
  \end{equation}
  Since $\nabla f(x^*) = \0$, we have $g_k - G_k u_k = \nabla f(x_k) - \nabla f(x^*) - \nabla^2 f(x_k) u_k$.
  Hence, the standard Taylor-type bound implied by \cref{asm:function-hessian-lipschitz} gives
  \begin{equation}
    \norm{g_k - G_k u_k}
    \leq
    \frac{M}{2} \norm{u_k}^2
    \leq
    \frac{M}{2 \sqrt{\mu}} \norm{u_k} \norm{u_k}_{G_k}
    \leq
    \frac{M}{2 \sqrt{\mu}} \Delta_k \norm{u_k}_{G_k},
  \end{equation}
  where the second inequality follows from $G_k \succeq \mu I$, and the last inequality uses \cref{eq:xk-xstar-dist-bound-Delta}.
  Plugging this bound and $\norm{G_k^{-1/2}} \leq \mu^{-1/2}$ into \cref{eq:uG-bound} yields
  \begin{equation}
    \norm{u_{k+1}}_{G_k}
    \leq
    \prn*{
      \norm{I - A_k}
      + \frac{M}{2 \mu} \Delta_k \norm{A_k}
    }
    \norm{u_k}_{G_k}
    \leq
    \prn*{
      \e^{E_k} - 1
      + \frac{3 M}{4 \mu} \Delta_k
    }
    \norm{u_k}_{G_k},
  \end{equation}
  where the last inequality follows from \cref{eq:Ak-norm-bound}.
  Combining this bound with \cref{eq:Delta-k-Gk-bound,eq:Delta-kp1-Gk-bound}, we obtain
  \begin{equation}
    \Delta_{k+1}^2
    \leq
    \prn*{1 + \frac{M}{\mu} \Delta_k}
    \prn*{1 + \frac{2 M}{\mu} \Delta_k}
    \prn*{\e^{E_k} - 1 + \frac{3 M}{4 \mu} \Delta_k}^2
    \Delta_k^2.
    \label{eq:Delta-recurrence-proof}
  \end{equation}
  Since $\frac{\e^t - 1}{t}$ is increasing in $t > 0$, we have $\frac{\e^t - 1}{t} \leq \frac{\e^{1/3} - 1}{1/3} < \frac{6}{5}$ for all $0 < t \leq \frac{1}{3}$.
  Thus $E_k \leq \Phi_k \leq \frac{1}{3}$ implies $\e^{E_k} - 1 \leq \frac{6}{5} E_k$.
  Using this bound, we have
  \begin{equation}
    \e^{E_k} - 1 + \frac{3 M}{4 \mu} \Delta_k
    \leq
    \frac{6}{5} E_k + \frac{3 M}{4 \mu} \Delta_k
    \leq
    \frac{6}{5} \Phi_k,
  \end{equation}
  where the last inequality follows from the definition of $\Phi_k$ in \cref{eq:def-Phi} and $n \kappa \geq 1$.
  Plugging this bound and \cref{eq:Deltak-bound} into \cref{eq:Delta-recurrence-proof} yields
  \begin{equation}
    \Delta_{k+1}^2
    \leq
    \prn*{1 + \frac{1}{24}} \prn*{1 + \frac{1}{12}} \prn*{\frac{6}{5} \Phi_k}^2
    \Delta_k^2
    =
    \frac{25}{24} \cdot \frac{13}{12} \cdot \frac{36}{25} \Phi_k^2 \Delta_k^2
    =
    \frac{13}{8} \Phi_k^2 \Delta_k^2.
  \end{equation}
  Using $13/8 < 2^2$, we obtain \cref{eq:Delta-recurrence}.

  Since $E_k \leq \Phi_k \leq \frac{1}{3} < n$, \cref{lem:E-recurrence} gives
  $
    E_{k+1}
    \leq
    \prn[\big]{1 - \frac{(1 - 2 \epsilon)^2}{6 n}} E_k
    + \frac{2 n M}{\mu} \Delta_k
  $.
  Combining this bound with \cref{eq:Delta-recurrence} yields
  \begin{equation}
    \Phi_{k+1}
    =
    E_{k+1} + \frac{8 n \kappa M}{\mu} \Delta_{k+1}
    \leq
    \prn[\bigg]{1 - \frac{(1 - 2 \epsilon)^2}{6 n}} E_k
    + \frac{8 n \kappa M}{\mu} \prn*{\frac{1}{4 \kappa} + 2 \Phi_k} \Delta_k.
    \label{eq:Phi-recurrence-proof}
  \end{equation}
  The coefficient of $\Delta_k$ is bounded as follows:
  \begin{equation}
    \frac{1}{4 \kappa} + 2 \Phi_k
    \leq
    \frac{1}{4} + \frac{2}{3}
    =
    \frac{11}{12}
    \leq
    1 - \frac{(1 - 2 \epsilon)^2}{6 n},
  \end{equation}
  where we used $\kappa \geq 1$, $\Phi_k \leq \frac{1}{3}$, $\epsilon \in [0, \frac{1}{2})$, and $n \geq 2$.
  Plugging this bound into \cref{eq:Phi-recurrence-proof} and using the definition of $\Phi_k$ in \cref{eq:def-Phi}, we obtain \cref{eq:Phi-recurrence}, which completes the proof.
\end{proof}

Combining the results above yields the following explicit superlinear convergence rate for $\Delta_k$.

\begin{theorem}
  Suppose that \cref{asm:function} holds.
  Then the following holds for all $i \in \N$:
  \begin{equation}
    \Delta_{K_1 + i}
    \leq
    \Delta_{K_1}
    \prn[\bigg]{1 - \frac{(1 - 2 \epsilon)^2}{6 n}}^{i(i+1)/2},
    \label{eq:Delta-superlinear-convergence}
  \end{equation}
  where $K_1$ is defined in \cref{eq:def-k123-K}.
\end{theorem}

\begin{proof}
  Let $q \coloneqq 1 - \frac{(1 - 2 \epsilon)^2}{6 n}$.
  By \cref{lem:Phi-is-small-for-large-k}, the inequalities~\cref{eq:Delta-recurrence,eq:Phi-recurrence} hold for all $k \geq K_1$.
  For all $i \in \N$, we thus have
  \begin{equation}
    2 \Phi_{K_1 + i}
    \leq
    2 \Phi_{K_1} q^i
    \leq
    q^{i+1},
  \end{equation}
  where the second inequality follows from $2 \Phi_{K_1} \leq \frac{2}{3} \leq q$.
  Combining this bound with \cref{eq:Delta-recurrence} gives
  $
    \Delta_{K_1 + i + 1}
    \leq
    q^{i+1}
    \Delta_{K_1 + i}
  $ for all $i \in \N$.
  Iterating this inequality completes the proof.
\end{proof}

\Cref{lem:global-linear-convergence} gives a linear rate for $\Delta_k$ when $0 \leq k < K_1$, whereas \cref{eq:Delta-superlinear-convergence} gives a superlinear rate when $k \geq K_1$.
Using $f(x_k) - f_* = \frac{\mu}{2} \Delta_k^2$ and $1 - t \leq \e^{-t}$ in \cref{eq:Delta-superlinear-convergence} yields the bound~\cref{eq:intro-superlinear-rate} stated in \cref{sec:introduction}.
Here, we have
\begin{equation}
  K_1 = \tilde \O(n + \kappa),
\end{equation}
since the definitions in \cref{eq:def-k123-K} give $k_1 = \tilde \O(\kappa)$, $k_2 = \tilde \O(n + \kappa)$, and $k_3 = \tilde \O(n)$ for fixed $\epsilon$.

\section{Doubly exponential convergence in the exact case}
\label{sec:exact-doubly-exponential-convergence}
This section assumes that $\epsilon = 0$ in \cref{con:inexact-pairs}, so \cref{alg:proposed-bfgs} computes exact generalized eigenpairs at each iteration.
In this case, we can obtain a faster convergence rate than in the previous section.

The following lemma bounds the potential $\Phi_k$, defined in \cref{eq:def-Phi}, in terms of $\Delta_{k-n+1}$.
\begin{lemma}
  \label{lem:exact-Phi-bound}
  Suppose that \cref{asm:function} holds and that $\epsilon = 0$ in \cref{con:inexact-pairs}.
  Then the following holds for all $k \geq n$:
  \begin{equation}
    \Phi_k
    \leq
    \frac{8 n \kappa M}{\mu} \Delta_{k-n+1}.
    \label{eq:exact-Phi-bound}
  \end{equation}
\end{lemma}

\begin{proof}
  \Cref{lem:exact-curvature-spectrum} with $(B, G) = (B_k, G_{k+1})$ shows that the eigenvalues of $B_{k+1}^{-1} G_{k+1}$ are given by
  \begin{equation}
    \max \set*{\lambda_1 (B_k^{-1} G_{k+1}), 1},\,
    \lambda_2 (B_k^{-1} G_{k+1}),\dots,
    \lambda_{n-1} (B_k^{-1} G_{k+1}),\,
    \min \set*{\lambda_n (B_k^{-1} G_{k+1}), 1}.
  \end{equation}
  Taking the maximum of each eigenvalue with $1$ gives
  \begin{equation}
    \max \set*{\lambda_i (B_{k+1}^{-1} G_{k+1}), 1}
    =
    \max \set*{\lambda_{i-1} (B_k^{-1} G_{k+1}), 1}
    \label{eq:proof-max-lambdai-1-equation}
  \end{equation}
  for $i = 2, \dots, n$, since the last one becomes the smallest value $1$, while the others remain in nondecreasing order.

  Setting $t = 1$ in \cref{eq:xkp1-path-relative-hessian-bound} gives $G_{k+1} \preceq \prn[\big]{1 + \frac{2 M}{\mu} \Delta_k} G_k$, and hence
  $
    \lambda_i (B_k^{-1} G_{k+1})
    \leq
    \prn[\big]{1 + \frac{2 M}{\mu} \Delta_k} \allowbreak
    \lambda_i (B_k^{-1} G_k)
  $.
  Plugging this bound into \cref{eq:proof-max-lambdai-1-equation} yields
  \begin{equation}
    \max \set*{\lambda_i (B_{k+1}^{-1} G_{k+1}), 1}
    \leq
    \prn*{1 + \frac{2 M}{\mu} \Delta_k}
    \max \set*{\lambda_{i-1} (B_k^{-1} G_k), 1}.
  \end{equation}
  Iterating this inequality gives
  \begin{equation}
    \lambda_n (B_k^{-1} G_k)
    \leq
    \max \set*{\lambda_1 (B_{k-n+1}^{-1} G_{k-n+1}), 1}
    \prod_{j = k-n+1}^{k-1}
    \prn*{1 + \frac{2 M}{\mu} \Delta_j}
    =
    \prod_{j = k-n+1}^{k-1}
    \prn*{1 + \frac{2 M}{\mu} \Delta_j},
  \end{equation}
  where the equality follows because \cref{lem:exact-curvature-spectrum} implies that $B_{k-n+1}^{-1} G_{k-n+1}$ has an eigenvalue equal to $1$.
  Similarly, we also have $\lambda_1 (B_k^{-1} G_k) \geq \prod_{j = k-n+1}^{k-1} \prn[\big]{1 + \frac{2 M}{\mu} \Delta_j}^{-1}$.

  Combining these eigenvalue bounds with the definition of $E_k$ in \cref{eq:def-Ek} yields
  \begin{equation}
    E_k
    \leq
    n \max_{1 \leq i \leq n} \abs*{\log \lambda_i (B_k^{-1} G_k)}
    \leq
    n \sum_{j = k-n+1}^{k-1}
    \log \prn*{1 + \frac{2 M}{\mu} \Delta_j}
    \leq
    \frac{2 n M}{\mu}
    \sum_{j = k-n+1}^{k-1} \Delta_j,
    \label{eq:proof-Ek-bound}
  \end{equation}
  where the last inequality follows from $\log(1 + t) \leq t$.
  Let $r \coloneqq 1 - \frac{1}{4 \kappa}$.
  Applying \cref{lem:global-linear-convergence} gives
  \begin{equation}
    \sum_{j = k-n+1}^{k-1} \Delta_j
    \leq
    \Delta_{k-n+1}
    \sum_{i = 0}^{n-2} r^i
    =
    \frac{1 - r^{n-1}}{1-r}
    \Delta_{k-n+1}
    =
    4 \kappa (1 - r^{n-1}) \Delta_{k-n+1}.
  \end{equation}
  Plugging this bound into \cref{eq:proof-Ek-bound} yields $E_k \leq \frac{8 n \kappa M}{\mu} (1 - r^{n-1}) \Delta_{k-n+1}$.
  \Cref{lem:global-linear-convergence} also gives $\Delta_k \leq r^{n-1} \Delta_{k-n+1}$.
  Plugging these two bounds into the definition of $\Phi_k$ in \cref{eq:def-Phi} completes the proof.
\end{proof}

Combining \cref{lem:exact-Phi-bound} with \cref{eq:Delta-recurrence} from the analysis of the inexact case yields the following recurrence.

\begin{proposition}
  \label{prop:exact-recurrence}
  Suppose that \cref{asm:function} holds and that $\epsilon = 0$ in \cref{con:inexact-pairs}.
  Let $K_2 \coloneqq k_1 + n$, where $k_1$ is defined in \cref{eq:def-k123-K}.
  Then the following holds for all $k \geq K_2$:
  \begin{align}
    \Delta_{k+1}
    \leq
    \frac{16 n \kappa M}{\mu} \Delta_k \Delta_{k-n+1}.
    \label{eq:exact-recurrence}
  \end{align}
\end{proposition}

\begin{proof}
  Combining \cref{lem:exact-Phi-bound} with \cref{eq:Deltak1-upperbound} yields $\Phi_k \leq \frac{8 n \kappa M}{\mu} \Delta_{k-n+1} \leq \frac{1}{6}$ for $k \geq k_1 + n$.
  Hence, \cref{eq:Delta-recurrence} holds for such $k$.
  Plugging this bound on $\Phi_k$ into \cref{eq:Delta-recurrence} proves \cref{eq:exact-recurrence}.
\end{proof}

Squaring both sides of \cref{eq:exact-recurrence} and using $f(x_k) - f_* = \frac{\mu}{2} \Delta_k^2$ yields the bound~\cref{eq:related-exact-recurrence} stated in \cref{sec:related-work} with $C = 512 n^2 \kappa^2 M^2 \mu^{-3}$.
\Cref{prop:exact-recurrence} also yields the following doubly exponential convergence rate.

\begin{theorem}
  \label{thm:exact-doubly-exponential-rate}
  Suppose that \cref{asm:function} holds and that $\epsilon = 0$ in \cref{con:inexact-pairs}.
  Let $K_2 = k_1 + n$, where $k_1$ is defined in \cref{eq:def-k123-K}.
  Let $\rho > 1$ be the positive root of $\rho^n = \rho^{n-1} + 1$.
  Then the following holds for all $i \in \N$:
  \begin{align}
    \Delta_{K_2 + i}
    \leq
    \Delta_{K_2}
    \exp(1 - \rho^i).
    \label{eq:exact-doubly-exponential-rate}
  \end{align}
\end{theorem}

\begin{proof}
  Let $c \coloneqq \frac{16 n \kappa M}{\mu}$.
  We prove \cref{eq:exact-doubly-exponential-rate} for all $i \in \N$ by induction.
  The base case $i = 0$ holds with equality.
  We next prove the induction step.
  Let $j \in \N$ and suppose that \cref{eq:exact-doubly-exponential-rate} holds for $i = 0, \dots, j$.
  Equation~\cref{eq:Deltak1-upperbound} gives $c \Delta_k \leq \frac{1}{3} \leq \e^{-1}$ for all $k \geq k_1 = K_2 - n$.
  This bound implies
  \begin{align}
    c \Delta_{K_2 + i}
    \leq
    \exp(-\rho^i)
    \label{eq:exact-induction-aux}
  \end{align}
  for $-n \leq i \leq 0$ because $\rho^i \leq 1$.
  The bound~\cref{eq:exact-induction-aux} also holds for $0 \leq i \leq j$ because $c \Delta_{K_2 + i} \leq c \Delta_{K_2} \exp(1 - \rho^i) \leq \exp(-\rho^i)$, where the first inequality uses the induction hypothesis and the second uses $c \Delta_{K_2} \leq \e^{-1}$.
  Setting $k = K_2 + j$ in \cref{eq:exact-recurrence} yields
  \begin{align}
    \Delta_{K_2 + j + 1}
    \leq
    c \Delta_{K_2 + j - n + 1} \Delta_{K_2 + j}
    \leq
    \Delta_{K_2} \exp(1 - \rho^j - \rho^{j-n+1})
    =
    \Delta_{K_2} \exp(1 - \rho^{j+1}),
  \end{align}
  where the second inequality uses \cref{eq:exact-induction-aux} with $i = j - n + 1$ and the induction hypothesis with $i = j$, and the equality follows from $\rho^{n-1} + 1 = \rho^n$.
  Thus, \cref{eq:exact-doubly-exponential-rate} holds for $i = j + 1$, completing the induction step and the proof.
\end{proof}

Using $f(x_k) - f_* = \frac{\mu}{2} \Delta_k^2$ in \cref{eq:exact-doubly-exponential-rate} yields the bound~\cref{eq:intro-doubly-exponential-rate} stated in \cref{sec:introduction}.
Here, we have $K_2 = \tilde \O(n + \kappa)$ since the definition of $k_1$ in \cref{eq:def-k123-K} gives $k_1 = \tilde \O(\kappa)$.

The rate in \cref{eq:exact-doubly-exponential-rate} depends on $n$ through $\rho$.
Combining $\rho^{n-1} (\rho - 1) = 1$ with $\frac{n (\rho - 1)}{\log n} \to 1$ as $n \to \infty$ \citep[Lemma~2]{griewank2008optimal} gives $\rho^n \frac{\log n}{n} \to 1$.
Thus, $\rho^i$ in \cref{eq:exact-doubly-exponential-rate} grows by a factor of approximately $\frac{n}{\log n}$ every $n$ iterations.
In contrast, this factor is $2$ for $n$-step quadratic convergence.

\section{Numerical experiments}
\label{sec:numerical-experiments}

This section compares the performance of \cref{alg:proposed-bfgs} with that of existing methods.
We implemented all the algorithms in Python~3.15.3 with JAX~\citep{jax2018github} and executed them on a computer with an Apple M5 Pro chip and 64~GB RAM.
The source code is available at \url{https://github.com/n-marumo/optimal-pair-bfgs}.

\paragraph{Compared algorithms.}
The algorithms compared in the experiments are as follows.
\begin{itemize}
  \item
  \Proposed is \cref{alg:proposed-bfgs} with the initial matrix $B_0$ suggested there.
  The eigenpairs are computed either inexactly by \cref{alg:b-lanczos} with $m = 3$ or exactly by a dense eigendecomposition.
  \item
  \AlgBFGS is the classical BFGS method.
  \item
  \AlgRN~\citep[Scheme~(4.17)]{rodomanov2021greedy} is the randomized variant of the BFGS method using \cref{eq:rw-coordinate-s}, which instead draws $s$ uniformly from the unit sphere.
  \item
  \AlgLYZ~\citep[Algorithm~7]{lin2022explicit} is the randomized variant of the BFGS method using \cref{eq:rw-scaled-s}, which instead sets $s = F_k^\top u$ with $u$ drawn uniformly from the unit sphere.
  \item
  \AlgJKRM~\citep[Algorithm~3]{jin2022sharpened} performs the classical BFGS update and then the update of \AlgLYZ at each iteration.
  \item
  \AlgGD is gradient descent with Armijo-type backtracking.
\end{itemize}

The methods \AlgRN, \AlgLYZ, and \AlgJKRM, like \Proposed with inexact eigenpairs, access the Hessian only through Hessian-vector products.
For \AlgBFGS, \AlgRN, \AlgLYZ, and \AlgJKRM, we set $B_0 = L I$ following \citep{rodomanov2021greedy,jin2022sharpened}, where $L$ is an upper bound on the largest eigenvalue of the Hessian computed as in \citep[Eq.~(5.5)]{rodomanov2021greedy}.
For globalization, their step size was determined by Armijo-type backtracking starting from $1$.
Following the experiments in \citep{rodomanov2021greedy,lin2022explicit,jin2022sharpened}, we did not apply the correction strategy of \AlgRN, \AlgLYZ, and \AlgJKRM.

\paragraph{Problem instances.}
We used the following three problems, which give 21 instances in total.
\begin{itemize}
  \item
  Quadratic function:
  \begin{align}
    \min_{x \in \R^n}\ 
    \frac{1}{2} \inner*{x}{A x},
    \label{eq:exp-quadratic}
  \end{align}
  where $A \in \pd^n$ has the eigenvalues $10^{-8(i-1)/(n-1)}$ for $1 \leq i \leq n$, and its eigenvectors form a random orthogonal matrix.
  We set $n \in \set*{100, 200, 500, 1000}$.
  \item
  Log-trace-exp function:
  \begin{align}
    \min_{x \in \R^n}\ 
    \log \tr \exp \prn*{A_0 + \sum_{i=1}^n x_i A_i}
    + \frac{\gamma}{2} \norm*{x}^2,
    \label{eq:exp-logsumexp}
  \end{align}
  where $A_0, \dots, A_n \in \R^{p \times p}$ are symmetric matrices and $\gamma > 0$.
  The first term is a smooth approximation of the largest eigenvalue of $A_0 + \sum_{i=1}^n x_i A_i$~\citep{nesterov2007smoothing}.
  Minimizing this eigenvalue is the dual of a semidefinite program~\citep[Eq.~(3.2)]{daspremont2008smooth}.
  The matrices $A_0, S_1, \dots, S_n \in \R^{p \times p}$ are the symmetric parts of random matrices with independent standard normal entries.
  For $1 \leq i \leq n$, we set $A_i = 10^{-4(i-1)/(n-1)} \prn*{S_i - \tr(W S_i) I}$, where $W \coloneqq \exp(A_0) / \tr \exp(A_0)$.
  As in \citep[Section~5.1]{rodomanov2021greedy}, the shift by $\tr(W S_i) I$ makes the gradient vanish at $x = \0$, and hence the optimal solution is $x^* = \0$.
  We set $n \in \set*{100, 200, 500, 1000}$, $p = 100$, and $\gamma = 10^{-6}$.
  \item
  Multi-class logistic regression:
  \begin{align}
    \min_{x \in \R^n}\ 
    \frac{1}{N} \sum_{i=1}^N \log \prn*{\sum_{j=1}^K \exp(\inner*{a_i}{w_j - w_{b_i}})}
    + \frac{\gamma}{2} \norm*{x}^2,
    \label{eq:exp-logistic}
  \end{align}
  where $x = (w_1, \dots, w_K)$ with $w_1, \dots, w_K \in \R^d$, the pairs $(a_i, b_i) \in \R^d \times \set*{1, \dots, K}$ for $1 \leq i \leq N$ are the data, and $\gamma > 0$.
  The number of variables is $n = d K$.
  The data are all the 13 multi-class datasets of LIBSVM~\citep{chang2011libsvm} with $100 \leq n \leq 1000$, normalized so that $\norm*{a_i} = 1$ for all $1 \leq i \leq N$ as in \citep{jin2022sharpened}.
  We set $\gamma = 10^{-6}$.
\end{itemize}
The initial point $x_0$ was drawn uniformly from the unit sphere for problems~\cref{eq:exp-quadratic,eq:exp-logsumexp}, and we set $x_0 = \0$ for problem~\cref{eq:exp-logistic}.

\begin{figure}[p]
  \centering
  \includegraphics{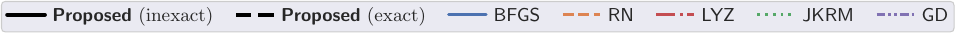}\par\smallskip
  \includegraphics{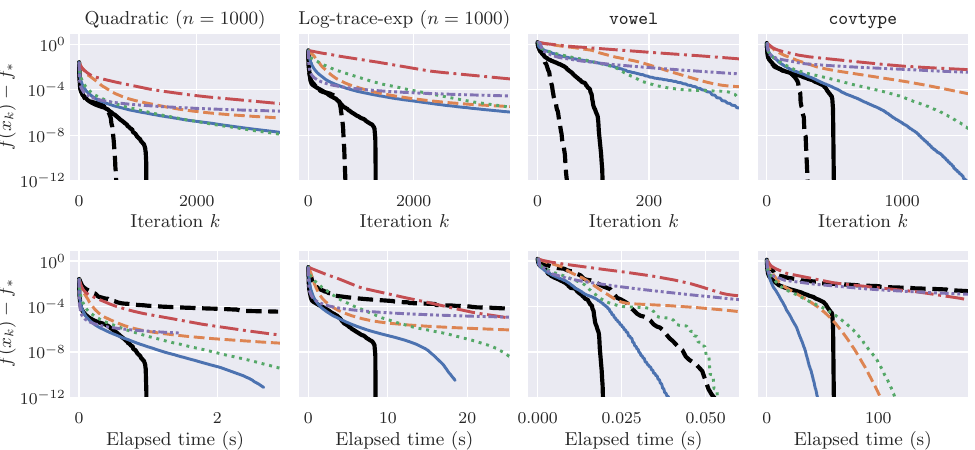}
  \caption{Numerical results on four instances.
    Top: number of iterations.
    Bottom: elapsed time.}
  \label{fig:experiments}
\end{figure}

\paragraph{Results.}
We ran each algorithm ten times with different random seeds until $\norm*{\nabla f(x_k)} \leq 10^{-8} \norm*{\nabla f(x_0)}$ held or the number of iterations reached $10^4$.
\Cref{tab:experiments} shows the number of iterations averaged over the ten runs.
\Cref{fig:experiments} illustrates how the objective value decreased on four instances in the run with random seed 0.
It uses problems~\cref{eq:exp-quadratic,eq:exp-logsumexp} with the largest $n$ and problem~\cref{eq:exp-logistic} with \DataVowel and \DataCovtype, the datasets with the smallest and the largest $N n$, respectively.

\begin{table}[p]
  \caption{Number of iterations required to reach $\norm*{\nabla f(x_k)} \leq 10^{-8} \norm*{\nabla f(x_0)}$, averaged over ten runs.
    A dash means that some run did not reach this accuracy within $10^4$ iterations.
    The two smallest numbers of iterations in each row are in bold.}
  \label{tab:experiments}
  \centering
  \small
  \setlength{\tabcolsep}{5pt}
  \begin{tabular}{@{}lrrrrrrrrr@{}}
  \toprule
  & & & \multicolumn{2}{c}{\textsf{Proposed}} & & & & & \\
  \cmidrule(lr){4-5}
  Problem & $N$ & $n$ & inexact & exact & \textsf{BFGS} & \textsf{RN} & \textsf{LYZ} & \textsf{JKRM} & \textsf{GD} \\
  \midrule
  Quadratic~\cref{eq:exp-quadratic} &  & 100 & \textbf{122} & \textbf{87} & 1072 & --- & 1822 & 781 & --- \\
   &  & 200 & \textbf{239} & \textbf{154} & 1954 & --- & 3633 & 1504 & --- \\
   &  & 500 & \textbf{578} & \textbf{338} & 4541 & --- & 9154 & 3504 & --- \\
   &  & 1000 & \textbf{1143} & \textbf{638} & 8257 & --- & --- & 6537 & --- \\
  \midrule
  Log-trace-exp~\cref{eq:exp-logsumexp} &  & 100 & \textbf{127} & \textbf{91} & 1534 & --- & 2320 & 1106 & --- \\
   &  & 200 & \textbf{252} & \textbf{167} & 2781 & --- & 4672 & 2129 & --- \\
   &  & 500 & \textbf{633} & \textbf{376} & 5982 & --- & --- & 4948 & --- \\
   &  & 1000 & \textbf{1288} & \textbf{729} & --- & --- & --- & 9227 & --- \\
  \midrule
  Logistic regression~\cref{eq:exp-logistic} & & & & & & & & & \\
  \quad \texttt{poker} & 25010 & 100 & \textbf{137} & \textbf{93} & 710 & 1777 & 1290 & 644 & --- \\
  \quad \texttt{vowel} & 528 & 110 & \textbf{119} & \textbf{66} & 634 & 2274 & 1382 & 555 & 4454 \\
  \quad \texttt{segment} & 2310 & 133 & \textbf{281} & \textbf{172} & 751 & 1322 & 1848 & 954 & --- \\
  \quad \texttt{sensit (acoustic)} & 78823 & 150 & \textbf{238} & \textbf{158} & 659 & 1772 & 1978 & 1000 & --- \\
  \quad \texttt{sensit (seismic)} & 78823 & 150 & \textbf{229} & \textbf{160} & 559 & 1708 & 1974 & 994 & --- \\
  \quad \texttt{pendigits} & 7494 & 160 & \textbf{264} & \textbf{170} & 1093 & 1433 & 2054 & 1038 & --- \\
  \quad \texttt{satimage} & 4435 & 216 & \textbf{303} & \textbf{215} & 1005 & 1684 & 2648 & 1270 & --- \\
  \quad \texttt{sensit (combined)} & 78823 & 300 & \textbf{446} & \textbf{308} & 685 & 2017 & 3746 & 1688 & --- \\
  \quad \texttt{connect-4} & 67557 & 378 & \textbf{512} & \textbf{378} & 1267 & 2529 & 4644 & 1808 & --- \\
  \quad \texttt{covtype} & 581012 & 378 & \textbf{495} & \textbf{310} & 1507 & 2989 & 4746 & 1951 & --- \\
  \quad \texttt{letter} & 15000 & 416 & \textbf{406} & \textbf{201} & 1121 & 2978 & 4607 & 2008 & 8912 \\
  \quad \texttt{sensorless} & 58509 & 528 & \textbf{675} & \textbf{517} & 822 & 3952 & 6889 & 2874 & --- \\
  \quad \texttt{dna} & 2000 & 540 & \textbf{898} & \textbf{452} & 1033 & 1691 & 6395 & 2496 & 8151 \\
  \bottomrule
\end{tabular}

\end{table}

In \cref{tab:experiments}, \Proposed with the exact eigenpairs required the fewest iterations on all 21 instances.
Although three Lanczos iterations make each iteration much cheaper, they increased the number of iterations only by a factor of 1.3 to 2.0.
Even with inexact eigenpairs, \Proposed required fewer iterations than all the existing methods on all 21 instances.

In the top row of \cref{fig:experiments}, the objective value of \Proposed decreased slowly at first and then dropped sharply, consistent with the linear and superlinear convergence established in \cref{sec:global-superlinear-convergence}.
This behavior appeared on all four instances, including the non-quadratic ones.
In the bottom row, \Proposed with inexact eigenpairs was faster than with exact ones on all four instances because of its much cheaper iterations.
It also converged faster than the existing methods on the first three instances despite its more expensive iterations.
On \DataCovtype, \AlgBFGS converged faster than \Proposed, whose fewer iterations did not compensate for its higher cost per iteration.

\section{Conclusion}
\label{sec:conclusion}

We identified the curvature pair that improves the Hessian approximation the most in a single BFGS update, as measured by the log-determinant divergence.
This optimal pair is the same for both orders of the arguments of the divergence and has a closed form determined by the extreme eigenpairs of $B^{-1} G$.
Based on this pair, we proposed a BFGS method with a gradient-descent safeguard that requires no prior knowledge of problem-dependent constants.

When the eigenpairs are approximated to a fixed relative accuracy, the method attains the rate $\exp(-\Omega(k^2))$ globally, after $\tilde \O(n + \kappa)$ iterations.
When they are computed exactly, the rate improves to the doubly exponential rate $\exp(-\e^{\Omega(k)})$.
Thus, the BFGS method can attain a non-asymptotic rate faster than $\exp(-\Omega(k^2))$ if the curvature pair is chosen optimally.
In our experiments, the method required fewer iterations than the existing methods on all instances, even with only three Lanczos iterations for the eigenpairs.

It remains open whether a non-asymptotic doubly exponential rate can be attained with inexact eigenpairs.
Future work also includes extending the optimal choice of curvature pairs to other quasi-Newton updates, such as the DFP and symmetric rank-one updates, and to limited-memory methods.

\appendix

\section{Deferred proofs}
\label{sec:deferred-proofs}

\subsection[Proof of Lemma~\ref{lem:E-bound}]{Proof of \cref{lem:E-bound}}
\label{sec:proof-E-bound}

\begin{proof}
  Using the triangle inequality and $\mu I \preceq G_k \preceq L I$, we have
  \begin{equation}
    E_k
    =
    E(G_k, B_k)
    \leq
    E(G_k, L I) + E(B_k, L I)
    \leq
    n \log \kappa + E(B_k, L I).
    \label{eq:Ek-upper-bound}
  \end{equation}
  We have $\abs*{\log t} \leq t - \log t = \phi(t) + 1$ for all $t > 0$.
  Hence, the expression for $D$ in \cref{eq:def-divergence} and the definition of $E$ in \cref{eq:def-E} give $E(B_k, L I) \leq D(B_k, L I) + n$.
  Plugging this bound into \cref{eq:Ek-upper-bound} yields
  \begin{equation}
    E_k
    \leq
    n + n \log \kappa + D(B_k, L I).
    \label{eq:Ek-D-upper-bound}
  \end{equation}

  We next bound $D(B_k, L I)$.
  Recall that \cref{alg:proposed-bfgs} sets $B_{k+1} = \BFGS(B_k, s, G_{k+1} s)$ with the vector $s \in \R^n$ defined by \cref{eq:def-s-alg}.
  Applying \cref{eq:general-forward-logdet-difference} with $(B, G, y) = (B_k, L I, G_{k+1} s)$ gives
  \begin{align}
    D(B_{k+1}, L I) - D(B_k, L I)
    &=
    \frac{\norm{s}_{G_{k+1}^2}^2}{L \norm{s}_{G_{k+1}}^2}
    - \frac{\norm{s}_{B_k^2}^2}{L \norm{s}_{B_k}^2}
    + \log \frac{\norm{s}_{B_k}^2}{\norm{s}_{G_{k+1}}^2}\\
    &\leq
    1 - \frac{\norm{s}_{B_k^2}^2}{L \norm{s}_{B_k}^2}
    + \log \frac{\norm{s}_{B_k}^2}{\mu \norm{s}^2}\\
    &\leq
    1
    - \frac{\norm{s}_{B_k}^2}{L \norm{s}^2}
    + \log \frac{\norm{s}_{B_k}^2}{\mu \norm{s}^2}
    \leq
    \log \kappa,
  \end{align}
  where the first inequality uses $\mu I \preceq G_{k+1} \preceq L I$, the second follows from the Cauchy--Schwarz inequality $\norm{s}_{B_k^2}^2 \norm{s}^2 \geq \norm{s}_{B_k}^4$, and the last follows from $1 - t + \log t \leq 0$ with $t = \frac{\norm{s}_{B_k}^2}{L \norm{s}^2}$.
  Summing this bound over the first $k$ iterations yields
  \begin{equation}
    D(B_k, L I) \leq D(B_0, L I) + k \log \kappa.
    \label{eq:DBkLI-upper-bound}
  \end{equation}
  Since the initialization of $B_0$ in \cref{alg:proposed-bfgs} gives $\kappa^{-1} I \preceq L^{-1} B_0 \preceq I$ and $\phi$ is decreasing on $(0, 1]$, the expression for $D$ in \cref{eq:def-divergence} gives
  \begin{equation}
    D(B_0, L I)
    =
    \sum_{i = 1}^n
    \phi \prn*{
      \lambda_i (L^{-1} B_0)
    }
    \leq
    n \phi(\kappa^{-1})
    =
    n \prn*{\kappa^{-1} - 1 + \log \kappa}
    \leq
    n \log \kappa.
  \end{equation}
  Combining this bound with \cref{eq:DBkLI-upper-bound,eq:Ek-D-upper-bound} completes the proof.
\end{proof}

\subsection[Proof of Lemma~\ref{lem:E-recurrence}]{Proof of \cref{lem:E-recurrence}}
\label{sec:proof-E-recurrence}

We first analyze a single update for general matrices $B$ and $G$, and then apply the result with $(B, G) = (B_k, G_{k+1})$.
Fix $B, G \in \pd^n$ such that $B \neq G$.
To simplify the notation, let $\lambda_i \coloneqq \lambda_i (B^{-1} G)$ for $i = 1, \ldots, n$ and let
\begin{equation}
  d
  \coloneqq
  \max_{1 \leq i \leq n} \abs*{1 - \lambda_i}
  =
  \max \set{1 - \lambda_1,\, \lambda_n - 1}
  > 0.
  \label{eq:def-d}
\end{equation}
Let $(\hat \lambda_1, \hat v_1)$ and $(\hat \lambda_n, \hat v_n)$ satisfy \cref{con:inexact-pairs}.
For $s$ defined in \cref{eq:def-s-alg}, let $B_+ \coloneqq \BFGS(B, s, Gs)$.

The following lemma gives a lower bound on the decrease in the log-determinant divergence when inexact generalized eigenpairs are used.
\begin{lemma}
  \label{lem:curvature-update-logdet-decrease}
  \begin{equation}
    D(G, B) - D(G, B_+)
    \geq
    \frac{(1 - 2 \epsilon)^2}{2}
    \frac{d^2}{1 + d}.
  \end{equation}
\end{lemma}

\begin{proof}
  We first bound $D(G, B_+) - D(G, B)$ by the corresponding quantity for $2 \times 2$ matrices.
  Let $
    \hat V
    \coloneqq
    \begin{bmatrix}
      \hat v_1, \hat v_n
    \end{bmatrix}
    \in
    \R^{n \times 2}
  $ and 
  $
    \tilde s
    \coloneqq
    \begin{bmatrix}
      \sqrt{\brk{\hat \lambda_1^{-1} - 1}_+},\,
      \sqrt{\brk{1 - \hat \lambda_n^{-1}}_+}
    \end{bmatrix}^\top
    \in \R^2
  $.
  The definition of $s$ in \cref{eq:def-s-alg} and \cref{con:inexact-pairs} give
  \begin{equation}
    s = \hat V \tilde s,
    \qquad
    \hat V^\top B \hat V = I \in \R^{2 \times 2},
    \qquad
    \hat V^\top G \hat V
    = \diag (\hat \lambda_1, \hat \lambda_n)
    \eqqcolon \tilde G.
    \label{eq:proof-curvature-update-reduced-identities}
  \end{equation}
  Since $B^{1/2} \hat V \in \R^{n \times 2}$ has orthonormal columns by \cref{eq:proof-curvature-update-reduced-identities}, we have $B^{1/2} \hat V \hat V^\top B^{1/2} \preceq I$, and hence $\hat V \hat V^\top \preceq B^{-1}$.
  When $y = Gs$, terms (C) and (D) in \cref{eq:rev-div-diff-decomposition} both vanish, and hence we have
  \begin{align}
    D(G, B_+) - D(G, B)
    &=
    1 
    - \frac{\norm{G s}_{B^{-1}}^2}{\norm{s}_G^2}
    + \log \frac{\norm{s}_G^2}{\norm{s}_B^2}\\
    &\leq
    1
    - \frac{\norm{\hat V^\top G s}^2}{\norm{s}_G^2}
    + \log \frac{\norm{s}_G^2}{\norm{s}_B^2}
    =
    1
    - \frac{\norm{\tilde G \tilde s}^2}{\norm{\tilde s}_{\tilde G}^2}
    + \log \frac{\norm{\tilde s}_{\tilde G}^2}{\norm{\tilde s}^2},
  \end{align}
  where the inequality follows from $\hat V \hat V^\top \preceq B^{-1}$, and the last equality follows from \cref{eq:proof-curvature-update-reduced-identities}.
  The last expression is obtained from the right-hand side of the first equality by replacing $(G, B, s)$ with $(\tilde G, I, \tilde s)$.
  We thus obtain
  \begin{equation}
    D(G, B_+) - D(G, B)
    \leq
    D (\tilde G, \tilde B_+) - D (\tilde G, I),
    \label{eq:proof-divergence-decrease-bound}
  \end{equation}
  where $\tilde B_+ \coloneqq \BFGS (I, \tilde s, \tilde G \tilde s) \in \R^{2 \times 2}$.
  
  Since $\tilde G = \diag (\hat \lambda_1, \hat \lambda_n)$ by \cref{eq:proof-curvature-update-reduced-identities} and $\hat \lambda_1 \leq \hat \lambda_n$ by \cref{eq:lam-lamhat-inequality-chain}, $\tilde s$ coincides with the vector $s$ in \cref{lem:exact-curvature-spectrum} with $(B, G) = (I, \tilde G)$.
  \Cref{lem:exact-curvature-spectrum} implies that the eigenvalues of $\tilde B_+^{-1} \tilde G$ are $\max \set{\hat \lambda_1, 1}$ and $\min \set{\hat \lambda_n, 1}$.
  We thus obtain $D(\tilde G, I) = \phi(\hat \lambda_1) + \phi(\hat \lambda_n)$ and $D(\tilde G, \tilde B_+) = \phi(\max \set{\hat \lambda_1, 1}) + \phi(\min \set{\hat \lambda_n, 1})$.
  Plugging these equations into \cref{eq:proof-divergence-decrease-bound} yields
  \begin{equation}
    D(G, B) - D(G, B_+)
    \geq
    \prn*{\phi(\hat \lambda_1) - \phi(\max \set{\hat \lambda_1, 1})}
    + \prn*{\phi(\hat \lambda_n) - \phi(\min \set{\hat \lambda_n, 1})}.
    \label{eq:proof-divergence-decrease-bound2}
  \end{equation}
  Note that both differences on the right-hand side are nonnegative, since $\phi(t)$ attains its minimum at $t = 1$.

  Let $\alpha \coloneqq (1 - 2 \epsilon) d$.
  If $d = \lambda_n - 1$, we have
  \begin{equation}
    \hat \lambda_n
    \geq
    \lambda_n - \epsilon (\lambda_n - \lambda_1)
    =
    1 + d - \epsilon (\lambda_n - \lambda_1)
    \geq
    1 + (1 - 2 \epsilon) d
    =
    1 + \alpha,
  \end{equation}
  where the first inequality follows from \cref{con:inexact-pairs-accuracy} and the second inequality follows from $\lambda_n - \lambda_1 = (\lambda_n - 1) + (1 - \lambda_1) \leq 2d$.
  Then \cref{eq:proof-divergence-decrease-bound2} gives
  \begin{align}
    D(G, B) - D(G, B_+)
    &\geq
    \phi(\hat \lambda_n) - \phi(\min \set{\hat \lambda_n, 1})\\
    &\geq
    \phi(1 + \alpha) - \phi(1)
    =
    \alpha - \log (1 + \alpha)
    \geq
    \frac{\alpha^2}{2 (1 + \alpha)},
  \end{align}
  where we used $\log(1 + t) \leq t - \frac{t^2}{2 (1 + t)}$ for $t > 0$.
  If $d = 1 - \lambda_1$, we have $\hat \lambda_1 \leq 1 - \alpha$ in a similar manner.
  Then \cref{eq:proof-divergence-decrease-bound2} gives
  \begin{equation}
    D(G, B) - D(G, B_+)
    \geq
    \phi(1 - \alpha) - \phi(1)
    =
    - \alpha - \log (1 - \alpha)
    \geq
    \frac{\alpha^2}{2},
  \end{equation}
  where we used $\log (1 - t) \leq -t - \frac{t^2}{2}$ for $0 \leq t < 1$.
  In both cases, we obtain the desired bound as follows:
  \begin{equation}
    D(G, B) - D(G, B_+)
    \geq
    \frac{\alpha^2}{2 (1 + \alpha)}
    =
    \frac{(1 - 2 \epsilon)^2}{2}
    \frac{d^2}{1 + (1 - 2 \epsilon) d}
    \geq
    \frac{(1 - 2 \epsilon)^2}{2}
    \frac{d^2}{1 + d}.
  \end{equation}
\end{proof}

The following lemma relates the decrease in the log-determinant divergence to that in $E$, as defined in \cref{eq:def-E}.

\begin{lemma}
  \label{lem:logdet-E-decrease-comparison}
  \begin{equation}
    D(G, B) - D(G, B_+)
    \leq
    d \prn*{E(G, B) - E(G, B_+)}.
  \end{equation}
\end{lemma}
\begin{proof}
  Let $\lambda_i^+ \coloneqq \lambda_i (B_+^{-1} G)$ for $i = 1, \ldots, n$.
  \Cref{lem:eigenvalue-interlacing} shows that the eigenvalues $\lambda_1^+, \ldots, \lambda_n^+$ consist of $\nu_1, \ldots, \nu_{n-1}$, and $1$, where $\nu_i \in [\lambda_i, \lambda_{i+1}]$ for $1 \leq i \leq n - 1$.

  We first show that $\lambda_i^+$ lies between $\lambda_i$ and $1$ for all $1 \leq i \leq n$.
  If $\lambda_i \leq 1$, then $\nu_1, \ldots, \nu_{i-1}, 1 \in (0, 1]$ and $\nu_i, \ldots, \nu_{n-1}, 1 \in [\lambda_i, \infty)$.
  The first inclusion shows that at least $i$ of the eigenvalues $\lambda_1^+, \ldots, \lambda_n^+$ are at most $1$, so $\lambda_i^+ \leq 1$.
  The second inclusion shows that at least $n - i + 1$ of them are at least $\lambda_i$, so $\lambda_i^+ \geq \lambda_i$.
  We thus have $\lambda_i^+ \in [\lambda_i, 1]$.
  Similarly, $\lambda_i \geq 1$ implies $\lambda_i^+ \in [1, \lambda_i]$.
  Using this observation, we have
  \begin{equation}
    E(G, B) - E(G, B_+)
    =
    \sum_{i=1}^n \prn*{\abs*{\log \lambda_i} - \abs*{\log \lambda_i^+}}
    =
    \sum_{\lambda_i \leq 1} \log \frac{\lambda_i^+}{\lambda_i}
    + \sum_{\lambda_i > 1} \log \frac{\lambda_i}{\lambda_i^+}
    =
    \sum_{i=1}^n \abs*{\log \frac{\lambda_i^+}{\lambda_i}}.
    \label{eq:E-difference-rewrite}
  \end{equation}
  For each $1 \leq i \leq n$, we also have
  \begin{equation}
    \phi(\lambda_i) - \phi(\lambda_i^+)
    =
    \log \frac{\lambda_i^+}{\lambda_i}
    + \lambda_i \prn*{1 - \frac{\lambda_i^+}{\lambda_i}}
    \leq
    (1 - \lambda_i) \log \frac{\lambda_i^+}{\lambda_i}
    \leq
    d \abs*{\log \frac{\lambda_i^+}{\lambda_i}},
  \end{equation}
  where the first inequality follows from $1 - t \leq - \log t$ with $t = \frac{\lambda_i^+}{\lambda_i}$ and the second inequality uses the definition of $d$ in \cref{eq:def-d}.
  Summing this bound over $1 \leq i \leq n$ and using \cref{eq:E-difference-rewrite} completes the proof.
\end{proof}

Combining \cref{lem:curvature-update-logdet-decrease,lem:logdet-E-decrease-comparison} yields
\begin{equation}
  E (G, B) - E (G, B_+)
  \geq
  \frac{(1 - 2 \epsilon)^2}{2} \frac{d}{1 + d}.
  \label{eq:E-decrease-from-d}
\end{equation}
We next bound $d$ from below in terms of $E(G, B)$.
If $d < 1$, then the definition in \cref{eq:def-d} gives $1 - d \leq \lambda_i \leq 1 + d \leq (1 - d)^{-1}$ for all $1 \leq i \leq n$, and hence $\abs*{\log \lambda_i} \leq - \log (1 - d)$.
Plugging this bound into the definition of $E(G, B)$ in \cref{eq:def-E} yields $E(G, B) \leq - n \log (1 - d)$.
We thus obtain
\begin{equation}
  d
  \geq
  1 - \e^{- E(G, B) / n}
  \geq
  1 - \frac{1}{1 + E(G, B) / n}
  =
  \frac{E(G, B)}{n + E(G, B)},
\end{equation}
where the second inequality follows from $\e^t \geq 1 + t$.
The above lower bound on $d$ is immediate when $d \geq 1$.
Since the right-hand side of \cref{eq:E-decrease-from-d} is increasing in $d$, the lower bound on $d$ yields
\begin{equation}
  E (G, B) - E (G, B_+)
  \geq
  \frac{(1 - 2 \epsilon)^2}{2} \frac{E(G, B)}{n + 2 E(G, B)}
  \geq
  \frac{(1 - 2 \epsilon)^2}{6 n} \min \set*{E(G, B), n},
  \label{eq:E-decrease-bound-E}
\end{equation}
where the last inequality follows from $\frac{3 t}{1 + 2 t} \geq \min \set*{t, 1}$ with $t = E(G, B) / n$.

We are now ready to prove \cref{lem:E-recurrence}, which gives a recurrence relation for $E_k = E(G_k, B_k)$.

\begin{proof}[Proof of \cref{lem:E-recurrence}]
  If $G_{k+1} = B_k$, then $B_{k+1} = B_k = G_{k+1}$ and hence $E_{k+1} = 0$.
  Since the right-hand side of \cref{eq:E-recurrence-bound} is nonnegative, the desired bound follows.
  We may therefore assume that $G_{k+1} \neq B_k$.

  Applying \cref{eq:E-decrease-bound-E} with $(B, G) = (B_k, G_{k+1})$, for which $B_+ = B_{k+1}$, and rearranging gives
  \begin{equation}
    E_{k+1}
    \leq
    E (G_{k+1}, B_k)
    - \frac{(1 - 2 \epsilon)^2}{6 n} \min \set*{E(G_{k+1}, B_k), n}.
  \end{equation}
  The right-hand side is increasing in $E(G_{k+1}, B_k)$.
  Using the triangle inequality $E(G_{k+1}, B_k) \leq E_k + E(G_{k+1}, G_k)$, we obtain
  \begin{align}
    E_{k+1}
    &\leq
    E_k + E(G_{k+1}, G_k)
    - \frac{(1 - 2 \epsilon)^2}{6 n} \min \set*{E_k + E(G_{k+1}, G_k), n}\\
    &\leq
    E_k + E(G_{k+1}, G_k)
    - \frac{(1 - 2 \epsilon)^2}{6 n} \min \set*{E_k, n},
    \label{eq:E-recurrence-G-change}
  \end{align}
  where the last inequality follows since $t \mapsto \min \set*{t, n}$ is nondecreasing on $[0, \infty)$.

  Setting $t = 1$ in \cref{eq:xkp1-path-relative-hessian-bound} gives
  \begin{align}
    \prn*{1 + \frac{2 M}{\mu} \Delta_k}^{-1} G_k
    \preceq
    G_{k+1}
    \preceq
    \prn*{1 + \frac{2 M}{\mu} \Delta_k} G_k,
  \end{align}
  and hence $\abs*{\log \lambda_i (G_k^{-1} G_{k+1})} \leq \log \prn[\big]{1 + \frac{2 M}{\mu} \Delta_k}$ for $1 \leq i \leq n$.
  Using the definition of $E$ in \cref{eq:def-E}, we obtain
  \begin{equation}
    E(G_{k+1}, G_k)
    \leq
    n \log \prn*{1 + \frac{2 M}{\mu} \Delta_k}
    \leq
    \frac{2 n M}{\mu} \Delta_k,
  \end{equation}
  where the last inequality follows from $\log (1 + t) \leq t$.
  Plugging this bound into \cref{eq:E-recurrence-G-change} completes the proof.
\end{proof}

\section*{Acknowledgments}
This work was partially supported by JSPS KAKENHI (23K28041 and 24K23853) and JST CREST (JPMJCR24Q2 and JPMJCR26Q2).

\bibliographystyle{abbrvnat_nodoi}
\bibliography{ref_bfgs}

\end{document}